\documentclass[11pt]{article}

\usepackage[a4paper,hmargin=25.5mm,vmargin=30mm]{geometry}
\usepackage{amsmath,amssymb,amsthm,mathtools}
\usepackage{enumitem}
\usepackage{booktabs}
\usepackage{lmodern}
\usepackage{microtype}
\usepackage{tikz}
\usepackage{flafter}
\usepackage{aliascnt}
\usepackage[colorlinks=true,linkcolor=cyan,citecolor=red,urlcolor=cyan]{hyperref}
\usepackage[capitalise,nameinlink,noabbrev]{cleveref}
\makeatletter
\ifdefined\Hy@theorem@refstepcounter
  \patchcmd{\cref@thmnoarg}{\refstepcounter}{\Hy@theorem@refstepcounter}{}{}
  \patchcmd{\cref@thmoptarg}{\refstepcounter[#1]}{\Hy@theorem@refstepcounter}{}{}
\fi
\makeatother
\newtheorem{theorem}{Theorem}[section]
\newtheorem{maintheorem}{Theorem}

\crefname{maintheorem}{Theorem}{Theorems}

\newaliascnt{lemma}{theorem}
\newtheorem{lemma}[lemma]{Lemma}
\aliascntresetthe{lemma}

\newaliascnt{proposition}{theorem}
\newtheorem{proposition}[proposition]{Proposition}
\aliascntresetthe{proposition}

\newaliascnt{corollary}{theorem}
\newtheorem{corollary}[corollary]{Corollary}
\aliascntresetthe{corollary}

\theoremstyle{definition}
\newaliascnt{definition}{theorem}

\aliascntresetthe{definition}

\newaliascnt{question}{theorem}
\newtheorem{question}[question]{Question}
\aliascntresetthe{question}

\theoremstyle{remark}
\newaliascnt{remark}{theorem}

\aliascntresetthe{remark}

\newaliascnt{example}{theorem}
\newtheorem{example}[example]{Example}
\aliascntresetthe{example}

\crefname{theorem}{Theorem}{Theorems}
\crefname{lemma}{Lemma}{Lemmas}
\crefname{proposition}{Proposition}{Propositions}
\crefname{corollary}{Corollary}{Corollaries}
\crefname{definition}{Definition}{Definitions}
\crefname{question}{Question}{Questions}
\crefname{remark}{Remark}{Remarks}
\crefname{example}{Example}{Examples}

\newcommand{\Z}{\mathbb Z}
\newcommand{\Bonds}{\mathcal{B}}
\newcommand{\Supp}{\Sigma}
\newcommand{\rank}{\operatorname{rank}}
\numberwithin{equation}{section}
\setlist[enumerate]{itemsep=.35em}
\begin{document}
\begin{center}
{\Large
{\bf Multiplicities of Graph Assignings and Group Connectivity}
}\\[7pt]
\end{center}
\begin{center}
Houshan Fu\\
School of Mathematics and Information Science, Guangzhou University\\
Guangzhou 510006, Guangdong, P. R. China\\
E-mail: fuhoushan@gzhu.edu.cn \\[15pt]
\end{center}
\begin{abstract}
The shores of a bond of a connected graph $G$ are the vertex sets of the two components remaining after its deletion.
An assigning of $G$ maps the set of all bond shores to $\{0,1\}$, and its multiplicity over a finite abelian group $\Gamma$ is the number of zero-sum functions from $V(G)$ to $\Gamma$ that sum to zero on a bond shore precisely when that shore is mapped to $0$.
We prove that the assigning multiplicities on $G$ depend on $\Gamma$ only through $|\Gamma|$ if and only if $G$ is outerplanar.
When restricted to finite abelian groups of odd order, the graphs with this property are characterized by four excluded minors.
Turning to group connectivity, we show that on graphs with no $W_4$, $K_{2,4}$, or $\Theta_{2,3,3}$ minor, $\Gamma$-connectivity implies $\Gamma'$-connectivity for any finite abelian groups $\Gamma,\Gamma'$ with $|\Gamma|\le|\Gamma'|$.
When $|\Gamma|\ge3$, such a graph is $\Gamma$-connected if and only if its strength is at least $(|\Gamma|-1)/(|\Gamma|-2)$ and, in case of equality, every partition attaining the strength yields a quotient containing a cycle of length $|\Gamma|-1$. The graphs excluding these three minors form the largest class closed under taking connected minors for which this criterion holds for all finite abelian groups of order at least three.
Finally, for each integer $d\ge2$, the wheel with $d+1$ rim vertices admits an assigning whose multiplicity counts the elements of order $d$ in every finite abelian group $\Gamma$.
Taken over all prime powers $d$, these multiplicities determine $\Gamma$ up to isomorphism.
Moreover, as $d$ tends to infinity through prime powers, the minimum number of vertices of a connected graph admitting such an assigning is asymptotic to $2\log d/\log\log d$.
\vspace{1ex} \vspace{1ex}
\end{abstract}
\section{Introduction}
Tutte \cite{Tutte1947,Tutte1954} introduced nowhere-zero flows as a dual notion to graph coloring. For every positive integer $k$, a plane graph admits a nowhere-zero $\Z_k$-flow if and only if its dual is $k$-colorable \cite[Theorem~3.2]{Jaeger1988}. Moreover, Tutte proved that every graph $G$ has a \emph{flow polynomial} whose evaluation at $|\Gamma|$ counts the nowhere-zero $\Gamma$-flows on $G$ for each finite abelian group $\Gamma$.

We generally follow Bondy and Murty~\cite{BondyMurty2008} for graph-theoretic terminology, but use \emph{bridge} for a cut edge. Unless stated otherwise, all graphs are finite, connected, and loopless, with parallel edges allowed. Throughout, $\Gamma$ and $\Gamma'$ denote finite abelian groups written additively.
We write $\Z_k$ for the cyclic group of order $k$, $\oplus$ for the direct sum of abelian groups, and $\Z_k^a$
for the direct sum of $a$ copies of $\Z_k$.
Let $G$ be a connected graph with a fixed orientation. The \emph{boundary} of an edge function $f\colon E(G)\to \Gamma$ is the function $\partial_G f\colon V(G)\to \Gamma$
defined by
\begin{equation}\label{eq:boundary}
 (\partial_G f)(v)\coloneqq\sum_{e\text{ leaving }v}f(e)
                 -\sum_{e\text{ entering }v}f(e).
\end{equation}
When the graph is clear, we write $\partial$ for $\partial_G$. Given $b\colon V(G)\to\Gamma$, an edge function $f$ is a \emph{$(\Gamma,b)$-flow} if $\partial f=b$, and simply a \emph{$\Gamma$-flow} when $b=0$. Moreover, $f$ is \emph{nowhere-zero} if $f(e)\ne0$ for every $e\in E(G)$.
As $G$ is connected, the image of $\partial$ is
\[
 Z(G,\Gamma)\coloneqq\Bigl\{b\colon V(G)\to \Gamma:\sum_{v\in V(G)}b(v)=0\Bigr\}.
\]

Jaeger, Linial, Payan, and Tarsi \cite{JLPT1992} introduced group connectivity as a nonhomogeneous analogue of the nowhere-zero flow problem: a graph $G$ is \emph{$\Gamma$-connected} if it admits a nowhere-zero $(\Gamma,b)$-flow for every $b\in Z(G,\Gamma)$. Although Tutte's $3$-flow conjecture asserts that every $4$-edge-connected graph admits a nowhere-zero $\Z_3$-flow \cite{Jaeger1988}, $4$-edge-connectivity does not imply $\Z_3$-connectivity \cite[Figure~2]{JLPT1992}. Accordingly, Jaeger et~al.~\cite[Conjecture~4]{JLPT1992} conjectured that every $5$-edge-connected graph is $\Z_3$-connected, while Lov\'asz, Thomassen, Wu, and Zhang \cite[Corollary~4.11]{LovaszEtAl2013} proved that $6$-edge-connectivity suffices.

If $G$ admits a nowhere-zero $\Gamma$-flow, then it admits a nowhere-zero $\Gamma'$-flow for every $\Gamma'$ with $|\Gamma'|\ge|\Gamma|$ \cite{Tutte1947,Tutte1954}. By contrast, this monotonicity fails for group connectivity: four internally vertex-disjoint paths of length three between two vertices form a graph that is $\Z_5$-connected but not $\Z_6$-connected \cite[Section~3.1]{JLPT1992}. Moreover, Langhede and Thomassen \cite[Theorem~4 and Corollary~5]{LanghedeThomassen2020} constructed planar graphs that are $\Gamma$-connected but not $\Gamma'$-connected, with $|\Gamma'|/|\Gamma|$ approaching $2$ from below. Nevertheless, they showed that $\Gamma$-connectivity implies $\Gamma'$-connectivity whenever $|\Gamma'|>8|\Gamma|^3$ \cite[Corollary~9]{LanghedeThomassen2020}.
In the special case $\Gamma=\Z_3$, Li, Lai, and Luo \cite[Theorem~1.6]{LiLaiLuo2017} proved that every $\Z_3$-connected graph is $\Gamma'$-connected for every $\Gamma'$ with $|\Gamma'|\ge4$.

Even for finite abelian groups of the same order, group connectivity can depend on the group structure.
Answering a question of Jaeger, Linial, Payan, and Tarsi \cite[Section~3.1]{JLPT1992}, Hu\v{s}ek, Moheln\'{\i}kov\'{a}, and \v{S}\'{a}mal \cite[Theorem~3]{HusekEtAl2020} showed that neither $\Z_2^2$-connectivity nor $\Z_4$-connectivity implies the other.
Indeed, examples in both directions exist among $3$-edge-connected graphs \cite[Theorem~1.4]{HanEtAl2021} and among $3$-connected cubic planar graphs \cite[Theorems~3 and~4]{LanghedeThomassen2024}. More recently, Li, Li, and Wang \cite[Theorem~1.5]{LiLiWang2026} gave a computer-free construction of $3$-edge-connected graphs that are $\Z_4$-connected but not $\Z_2^2$-connected.
Each graph in these examples is either $\Z_4$-connected or $\Z_2^2$-connected. Because the two groups have the same order, it admits a nowhere-zero flow over both \cite{Tutte1947}. Only a nonzero boundary can therefore witness the failure of group connectivity.

For a prescribed boundary $b\in Z(G,\Gamma)$, Kochol \cite[Theorem~1]{Kochol2022} proved that the number of nowhere-zero $(\Gamma,b)$-flows on $G$ depends only on $|\Gamma|$ and the bond shores on which $b$ sums to zero. A \emph{bond} of $G$ is a minimal nonempty edge cut, and its \emph{shores} are the vertex sets of the two components remaining after its deletion. Adapting Kochol \cite[Section~2]{Kochol2022}, we define an \emph{assigning} of $G$ as a function from the set of all bond shores of $G$ to $\{0,1\}$ (omitting $\emptyset$ and $V(G)$, on which every $b\in Z(G,\Gamma)$ sums to zero). For $b\in Z(G,\Gamma)$, the induced assigning $\alpha_{G,b}$ is given on each shore $X$ by
\begin{equation}\label{eq:induced-assigning}
 \alpha_{G,b}(X)\coloneqq
 \begin{cases}
  0,&\displaystyle\sum_{v\in X}b(v)=0,\\
  1,&\text{otherwise}.
 \end{cases}
\end{equation}
More precisely, each assigning $\alpha$ induced over some finite abelian group has an \emph{assigning polynomial} $F(G,\alpha;t)$ satisfying
\begin{equation}\label{eq:kochol-count}
 F(G,\alpha;|\Gamma|)
 =\bigl|\{f\colon E(G)\to \Gamma\setminus\{0\}:\partial f=b\}\bigr|
 \qquad\bigl(b\in Z(G,\Gamma),\ \alpha_{G,b}=\alpha\bigr).
\end{equation}
When $b=0$, the assigning $\alpha_{G,b}$ vanishes identically, and $F(G,\alpha_{G,b};t)$ reduces to the flow polynomial.
Kochol \cite{Kochol2024} later extended assigning polynomials to regular matroids.

In view of \eqref{eq:kochol-count}, the graph $G$ is $\Gamma$-connected if and only if $F(G,\alpha;|\Gamma|)>0$ for every assigning $\alpha$ induced over $\Gamma$.
In particular, when $|\Gamma|=|\Gamma'|$, Fu, Ren, and Wang \cite[Corollary~3.5]{FuRenWang2025} observed that $\Gamma'$-connectivity implies $\Gamma$-connectivity if every assigning induced over $\Gamma$ also occurs over $\Gamma'$.
Returning to the order-four examples above, each graph $G$ is $\Gamma'$-connected but not $\Gamma$-connected for $\{\Gamma,\Gamma'\}=\{\Z_4,\Z_2^2\}$. If $b$ witnesses the failure of $\Gamma$-connectivity, then $F(G,\alpha_{G,b};4)=0$ by \eqref{eq:kochol-count}, so $\alpha_{G,b}$ cannot be induced over $\Gamma'$.

We now ask not only which assignings occur, but also how many boundaries induce each one. The \emph{multiplicity} of an assigning $\alpha$ over $\Gamma$ is
\begin{equation}\label{eq:assigning-multiplicity}
 \widetilde m_G(\alpha;\Gamma)
 \coloneqq|\{b\in Z(G,\Gamma):\alpha_{G,b}=\alpha\}|.
\end{equation}
Fu, Ren, and Wang \cite[Theorem~4.2]{FuRenWang2025} counted all nowhere-zero $\Gamma$-valued edge functions on $G$ by summing over $b\in Z(G,\Gamma)$. Grouping the summands according to $\alpha_{G,b}$ yields
\[
 (|\Gamma|-1)^{|E(G)|}
 =\sum_{\alpha:\,\widetilde m_G(\alpha;\Gamma)>0}
   \widetilde m_G(\alpha;\Gamma)F(G,\alpha;|\Gamma|).
\]
When $\Gamma$ is the additive group of a finite field, Chen, Cao, Fu, and Wang \cite{ChenCaoFuWang2026} obtained an equivalent formula in terms of their boundary arrangement.
For fixed $\alpha$ and $|\Gamma|$, the value $F(G,\alpha;|\Gamma|)$ does not depend on the structure of $\Gamma$. The multiplicity, however, can vary even when the set of induced assignings remains unchanged, as \cref{ex:same-support-different-multiplicity} illustrates on $K_4$ for $\Z_8$ and $\Z_4\oplus\Z_2$. This leads us to ask for which connected graphs the multiplicity of every assigning depends on $\Gamma$ only through $|\Gamma|$. For finite abelian groups $\Gamma$ and $\Gamma'$ of the same order, we define the relation $\equiv_G$ by
\[
 \Gamma\equiv_G\Gamma' \iff\widetilde m_G(\alpha;\Gamma)=\widetilde m_G(\alpha;\Gamma')\quad\text{for every assigning }\alpha\text{ of }G.
\]
If $\Gamma\not\equiv_G\Gamma'$, we say that $G$
\emph{distinguishes} $\Gamma$ and $\Gamma'$.

Because a boundary sums to opposite values on the two shores of each bond, one sum per bond suffices. Fix a root $v_0\in V(G)$ and define the \emph{shore matrix} $M_G$ of $G$ to be the $(0,1)$-matrix whose rows are the incidence vectors of the shores avoiding $v_0$, with columns indexed by $V(G)\setminus\{v_0\}$.
Omitting the root coordinate identifies the boundaries that sum to zero on each selected shore with the kernel of the corresponding row submatrix of $M_G$ over $\Gamma$. We compute these kernel sizes using Smith normal form and recover the assigning multiplicities by the inclusion-exclusion principle.
To state the resulting comparison criteria, we denote by
\[
 \Gamma[d]\coloneqq\{\gamma\in \Gamma:d\gamma=0\}
\]
the \emph{$d$-torsion subgroup} of $\Gamma$ for each integer $d\ge1$.
When $|\Gamma|=|\Gamma'|$, \cref{thm:factor-comparison} shows that $\Gamma\equiv_G\Gamma'$ if and only if $|\Gamma[d]|=|\Gamma'[d]|$ for every invariant factor $d$ of every row submatrix of $M_G$. Moreover, according to \cref{prop:square-comparison}, testing whether $\Gamma\equiv_G\Gamma'$ reduces to comparing kernel sizes on the nonsingular square row submatrices of $M_G$.

A graph is \emph{outerplanar} if it admits a plane embedding in which every vertex lies on the boundary of the outer face. Our first main result characterizes the graphs on which assigning multiplicities depend only on the group order.
\begin{maintheorem}\label{thm:outerplanar-rigidity}
For a connected graph $G$ and any root $v_0\in V(G)$, the following
statements are equivalent:
\begin{enumerate}[label=\textup{(\roman*)}]
\item $G$ is outerplanar.
\item The matrix $M_G$ is totally unimodular.
\item $\Gamma\equiv_G \Gamma'$ for all finite abelian groups $\Gamma,\Gamma'$ of the same order.
\item $\Z_4\equiv_G\Z_2^2$.
\end{enumerate}
\end{maintheorem}

Evaluating \eqref{eq:obstruction-kernel} at $p=2$ shows that each of the two excluded minors for outerplanarity, $K_4$ and $K_{2,3}$, admits an assigning of multiplicity $|\Gamma[2]|-1$, which equals $1$ for $\Z_4$, $3$ for $\Z_2^2$, and $0$ for every finite abelian group of odd order. Which minors arise when we restrict the comparison to finite abelian groups of the same odd order? For each integer $m\ge3$, let $W_m$ denote the wheel with $m$ rim vertices.
For positive integers $r,s,t$, write $\Theta_{r,s,t}$ for the graph formed by three internally vertex-disjoint paths of lengths $r,s,t$ joining two distinct vertices. Let $H_4$ be the graph obtained from $K_4$ by subdividing two adjacent edges once each, and set
\[
 \mathcal F\coloneqq\{W_4,K_{2,4},\Theta_{2,3,3},H_4\}.
\]

\begin{maintheorem}\label{thm:binary-torsion-classification}
For a connected graph $G$ and any root $v_0\in V(G)$, the following
statements are equivalent:
\begin{enumerate}[label=\textup{(\roman*)}]
\item $G$ has no minor in $\mathcal F$.
\item All invariant factors of every row submatrix of $M_G$ belong to $\{1,2\}$.
\item Every nonsingular square submatrix of $M_G$ has determinant $\pm 2^j$ for some integer $j\ge0$.
\item $\Gamma\equiv_G \Gamma'$ for all finite abelian groups $\Gamma,\Gamma'$ of the same odd order.
\item $\Z_9\equiv_G\Z_3^2$.
\end{enumerate}
\end{maintheorem}

For a graph $G$ with no minor in $\mathcal F$, \cref{thm:binary-torsion-classification}\textup{(iv)} and \eqref{eq:kochol-count} imply that $\Gamma$-connectivity depends only on $|\Gamma|$ when $|\Gamma|$ is odd. When $|\Gamma|$ is even, the assigning multiplicities may still depend on $|\Gamma[2]|$. Indeed, if $G$ is nonouterplanar and $|\Gamma|=|\Gamma'|$, then \cref{cor:binary-torsion-comparison} yields
\[
 \Gamma\equiv_G\Gamma'\iff|\Gamma[2]|=|\Gamma'[2]|.
\]
Does this dependence on $|\Gamma[2]|$ persist for group connectivity? Set $\mathcal F'\coloneqq\mathcal F\setminus\{H_4\}=\{W_4,K_{2,4},\Theta_{2,3,3}\}$. \Cref{thm:group-connectivity}\textup{(i)} establishes that group connectivity is monotone in the group order even on the larger class of graphs with no minor in $\mathcal F'$.

To state the strength criterion, let $\mathcal P$ be a partition of $V(G)$ (whose parts need not induce connected subgraphs), and write $E_G(\mathcal P)$ for the set of edges joining distinct parts. The \emph{quotient graph} $G/\mathcal P$ has vertex set $\mathcal P$ and edge set $E_G(\mathcal P)$, where each edge joins the parts containing its ends.
We retain parallel edges and write $C_2$ for a cycle of length two.
The \emph{strength} of $G$ (see \cite{CatlinEtAl1992}) is defined by
\begin{equation}\label{eq:strength}
 \eta(G)\coloneqq\min_{|\mathcal P|\ge2}
 \frac{|E_G(\mathcal P)|}{|\mathcal P|-1}\quad (|V(G)|\ge2),
 \qquad \eta(K_1)\coloneqq\infty.
\end{equation}
For $q\ge3$, Li, Lai, and Luo \cite[Theorem~3.8(i)]{LiLaiLuo2017} proved that every $\Z_q$-connected graph $G$ on at least two vertices satisfies $\eta(G)\ge(q-1)/(q-2)$.
On graphs with no minor in $\mathcal F'$, we show that the same bound is necessary for $\Gamma$-connectivity whenever $|\Gamma|=q$, and that an additional condition on the partitions attaining $\eta(G)$ is needed only when $q\in\{3,4\}$ and $\eta(G)=(q-1)/(q-2)$.

\begin{maintheorem}\label{thm:group-connectivity}
Let $G$ be a connected graph. If $G$ has no minor in $\mathcal F'$, then the following statements hold for all finite abelian groups $\Gamma,\Gamma'$.
\begin{enumerate}[label=\textup{(\roman*)}]
\item If $G$ is $\Gamma$-connected and $|\Gamma|\le|\Gamma'|$, then $G$ is $\Gamma'$-connected.
\item Suppose $|\Gamma|\ge3$. Then $G$ is $\Gamma$-connected if and only if
\[
 \eta(G)\ge\frac{|\Gamma|-1}{|\Gamma|-2}
\]
and, in case of equality, $G/\mathcal P$ contains a cycle of length $|\Gamma|-1$ for every partition $\mathcal P$ attaining $\eta(G)$.
\item If $G$ is $\Gamma$-connected and $|\Gamma|\ge3$, then
\[
 \eta(G)=\frac{|\Gamma|-1}{|\Gamma|-2}
 \iff G/\mathcal P\cong C_{|\Gamma|-1}\quad\text{for some partition $\mathcal P$ of $V(G)$.}
\]
\end{enumerate}
Moreover, a connected graph $G$ has no minor in $\mathcal F'$ if and only if the criterion in \textup{(ii)} holds for every connected minor of $G$ and every $\Gamma\in\{\Z_3,\Z_4,\Z_5\}$.
\end{maintheorem}

Consequently, the graphs with no minor in $\mathcal F'$ form the largest class closed under taking connected minors for which the strength criterion in \cref{thm:group-connectivity}\textup{(ii)} holds for all finite abelian groups of order at least three.
On any graph $G$ in this class with $|\Gamma|\ge3$, the reduction criterion \eqref{eq:reduction-test} shows that $G$ is $\Gamma$-connected if and only if it reduces to $K_1$ by contracting cycles of length less than $|\Gamma|$ and, when $|\Gamma|=4$, copies of $K_{3,3}-e$.
Moreover, in the case $|\Gamma|=4$, Lai \cite[Theorem~1.5]{Lai1999} proved that every collapsible graph (defined in \cref{sec:connectivity}) is $\Gamma$-connected for every abelian group $\Gamma$ of order $4$. \Cref{cor:four-collapse} establishes the converse for graphs with no minor in $\mathcal F'$.

Every wheel contains two edge-disjoint spanning trees and is therefore $\Gamma$-connected whenever $|\Gamma|\ge4$ \cite[Theorem~3.1]{JLPT1992}. Yet the equivalence of \textup{(i)} and \textup{(v)} in \cref{thm:binary-torsion-classification} shows that $\Z_9\equiv_{W_3}\Z_3^2$ whereas $\Z_9\not\equiv_{W_4}\Z_3^2$, where $W_3=K_4$.
The two groups have trivial $2$-torsion subgroups but $3$-torsion subgroups of orders $3$ and $9$, respectively.
For fixed $|\Gamma|$, which of the orders $|\Gamma[d]|$ suffice to determine the assigning multiplicities on a wheel, and how does deleting spokes affect the answer? To address this question, let $G$ be the graph obtained from $W_m$ by retaining the rim and $s$ spokes, where $2\le s\le m$. The neighbors of the hub partition the rim into $s$ arcs of lengths $\ell_1,\ldots,\ell_s$ in cyclic order, measured in edges. Write $G=W(\ell_1,\ldots,\ell_s)$ and set $\ell_{\max}\coloneqq\max_{1\le i\le s}\ell_i$. Then $m=\ell_1+\cdots+\ell_s$, and $\ell_{\max}=1$ precisely when $G=W_m$.
Besides $W_3$ and $W_4$, this family contains three other excluded minors from \cref{thm:outerplanar-rigidity,thm:binary-torsion-classification}:
\begin{equation}\label{eq:wheel-obstructions}
 K_{2,3}\cong W(2,2),\qquad
 \Theta_{2,3,3}\cong W(3,3),\qquad H_4\cong W(2,2,1).
\end{equation}

\begin{maintheorem}\label{main:wheels}
Let $G=W(\ell_1,\ldots,\ell_s)$.
\begin{enumerate}[label=\textup{(\roman*)}]
\item For any finite abelian groups $\Gamma,\Gamma'$ of the same order,
\[
 \Gamma\equiv_G\Gamma'
 \iff
 |\Gamma[d]|=|\Gamma'[d]|\quad\text{for every integer }2\le d\le m-\ell_{\max}.
\]
\item For each integer $2\le d\le m-\ell_{\max}$, there exists an assigning $\alpha_d$ of $G$ such that
\[
 \widetilde m_G(\alpha_d;\Gamma)
 =|\{\gamma\in\Gamma:\operatorname{ord}(\gamma)=d\}|
\]
for every finite abelian group $\Gamma$, where $\operatorname{ord}(\gamma)$ denotes the order of $\gamma$ in $\Gamma$.
\end{enumerate}
\end{maintheorem}

The multiplicities $\widetilde m_{W_{d+1}}(\alpha_d;\Gamma)$ for prime powers $d\ge2$ determine $\Gamma$ up to isomorphism via \cref{cor:wheel-recovery}\textup{(ii)}.
At a fixed order $q\ge2$, this raises a natural question: which connected graphs $G$ distinguish every pair of nonisomorphic abelian groups of order $q$?
\Cref{thm:fixed-order} characterizes these graphs in terms of the invariant factors of the row submatrices of $M_G$.
When $G=W(\ell_1,\ldots,\ell_s)$, \cref{cor:wheel-fixed-order} reduces the condition to $m-\ell_{\max}\ge\max_{p\mid q}p^{\lfloor\nu_p(q)/2\rfloor}$, where $\nu_p(q)$ is the $p$-adic valuation of $q$.
Whether or not this inequality holds, \cref{thm:minimum-tests} characterizes the sets of prime powers $d$ in $[2,m-\ell_{\max}]$ for which the multiplicities of $\alpha_d$ determine all assigning multiplicities on $G$ for abelian groups of order~$q$. It also determines the minimum size of such a set.

Turning to a single pair of nonisomorphic abelian groups $\Gamma$ and $\Gamma'$ of order $q$, let $d_0$ be the least positive integer with $|\Gamma[d_0]|\ne|\Gamma'[d_0]|$. From \cref{lem:first-difference}\textup{(i)} we know that $d_0$ is a prime power and $d_0^2\mid q$. According to \cref{main:wheels}\textup{(i)}, $W_{d_0+1}$ is the smallest wheel distinguishing the pair, and it is minor-minimal with this property in view of \cref{thm:wheel-minimal}.
How few vertices suffice to distinguish the pair or to realize the multiplicity in \cref{main:wheels}\textup{(ii)} for $d=d_0$ over every finite abelian group?
\Cref{thm:minimum-wheel} shows that $W_{d_0+1}$ attains both minima precisely when $d_0\le4$, whereas \cref{thm:asymptotic-order} proves that both are asymptotic to $2\log d_0/\log\log d_0$ as $d_0\to\infty$.

The remainder of the paper is organized as follows. \Cref{sec:comparison,sec:graph-operations} develop the comparison tools, which we use in \cref{sec:classifications} to prove \cref{thm:outerplanar-rigidity,thm:binary-torsion-classification}. \Cref{sec:connectivity,sec:wheels} contain the proofs of \cref{thm:group-connectivity,main:wheels}, respectively. Finally, \cref{sec:questions} studies minor-minimal and minimum-order distinguishing graphs and poses two open questions.

\section[Assigning multiplicities and their comparison]{Assigning multiplicities and their comparison}\label{sec:comparison}

To decide whether $\Gamma\equiv_G\Gamma'$, we express assigning multiplicities in terms of kernel sizes and evaluate those sizes from $|\Gamma|$ and the subgroup orders $|\Gamma[d]|$.

\subsection[Zero sets and kernel sizes]{Zero sets and kernel sizes}\label{sec:zero-sets}

For a subset $X\subseteq V(G)$, define the edge cut
\[
 \delta_G(X)\coloneqq
 \{e\in E(G):e\text{ has exactly one end in }X\}.
\]
Because $G$ is connected, $\delta_G(X)$ is a bond precisely when $X$ belongs to the family
\begin{equation}\label{eq:shores}
 \Lambda(G)\coloneqq\{\emptyset\ne X\subsetneq V(G):
 G[X]\text{ and }G[V(G)\setminus X]\text{ are connected}\},
\end{equation}
where $G[X]$ denotes the subgraph of $G$ induced by $X$. Since $\Lambda(G)$ depends only on the underlying simple graph, replacing each parallel class by a single edge preserves all assigning multiplicities.

Write $\Bonds(G)$ for the set of bonds of $G$. Given $b\in Z(G,\Gamma)$, a bond $B$ with shores $X$ and $X^c\coloneqq V(G)\setminus X$ is \emph{$b$-compatible} if $\sum_{v\in X}b(v)=0$ \cite[Definition~1.4]{FuRenWang2025}. As $b$ sums to zero over $V(G)$, this condition is equivalent to $\sum_{v\in X^c}b(v)=0$ and is independent of the choice of shore.
To express compatibility in independent coordinates, fix a root $v_0\in V(G)$ and let $X_B$ denote the unique shore of a bond $B\in\Bonds(G)$ avoiding $v_0$.
Each boundary $b\in Z(G,\Gamma)$ is determined by its restriction $b_0\coloneqq b|_{V(G)\setminus\{v_0\}}$. Conversely, every vector $b_0\in\Gamma^{V(G)\setminus\{v_0\}}$ extends uniquely to a boundary $b\in Z(G,\Gamma)$ via
\begin{equation}\label{eq:boundary-extension}
 b(v_0)=-\sum_{v\in V(G)\setminus\{v_0\}}b_0(v).
\end{equation}
With respect to these coordinates, the shore matrix $M_G$ has entries
\begin{equation}\label{eq:shore-matrix}
 (M_G)_{B,v}\coloneqq
 \begin{cases}
 1,&v\in X_B,\\
 0,&v\notin X_B
 \end{cases}
 \qquad(B\in\Bonds(G),\ v\in V(G)\setminus\{v_0\}).
\end{equation}
Since $(M_Gb_0)_B=\sum_{v\in X_B}b(v)$ for every $B\in\Bonds(G)$, the set of $b$-compatible bonds is
\begin{equation}\label{eq:compatible-zero-set}
 \Bonds(G,b)\coloneqq\Bigl\{B\in\Bonds(G):\sum_{v\in X_B}b(v)=0\Bigr\}
 =\{B\in\Bonds(G):(M_Gb_0)_B=0\}.
\end{equation}
From \eqref{eq:induced-assigning}, we identify the zero set of $\alpha_{G,b}$ with $\Bonds(G,b)$.

We define the \emph{multiplicity function} $m_G(\cdot;\Gamma)$ on subsets $\mathcal S\subseteq\Bonds(G)$ and its \emph{support} $\Supp(G,\Gamma)$ by
\begin{equation}\label{eq:zero-set-multiplicity}
 m_G(\mathcal S;\Gamma)\coloneqq|\{b\in Z(G,\Gamma):\Bonds(G,b)=\mathcal S\}|,\quad \Supp(G,\Gamma)\coloneqq\{\mathcal S\subseteq\Bonds(G):m_G(\mathcal S;\Gamma)>0\}.
\end{equation}
Each subset $\mathcal S\subseteq\Bonds(G)$ corresponds to the assigning $\alpha$ defined by
\[
 \alpha(X)=0\iff\delta_G(X)\in \mathcal S\qquad(X\in\Lambda(G)),
\]
for which \eqref{eq:assigning-multiplicity} and \eqref{eq:zero-set-multiplicity} imply
\[
m_G(\mathcal S;\Gamma)=\widetilde m_G(\alpha;\Gamma).
\]
Any assigning not arising in this way satisfies $\alpha(X)\ne\alpha(X^c)$ for some $X\in\Lambda(G)$, and therefore has $\widetilde m_G(\alpha;\Gamma)=0$ for every finite abelian group $\Gamma$. Consequently, whenever $|\Gamma|=|\Gamma'|$,
\begin{equation}\label{eq:equiv-multiplicity}
\Gamma\equiv_G \Gamma'\iff m_G(\mathcal S;\Gamma)=m_G(\mathcal S;\Gamma')\quad\text{for every }\mathcal S\subseteq\Bonds(G).
\end{equation}
When $\Gamma$ is the additive group of a finite field, $m_G(\mathcal S;\Gamma)$ counts the boundaries lying on precisely the hyperplanes indexed by $\mathcal S$ in the boundary arrangement of Chen, Cao, Fu, and Wang \cite{ChenCaoFuWang2026}.

For $|V(G)|\ge2$, the identity $\sum_{\mathcal S\subseteq\Bonds(G)}m_G(\mathcal S;\Gamma)=|Z(G,\Gamma)|=|\Gamma|^{|V(G)|-1}$ recovers the order $|\Gamma|$.
Even with $|\Gamma|$ fixed, however, the support $\Supp(G,\Gamma)$ need not determine the individual multiplicities, as the following example shows.

\begin{example}\label{ex:same-support-different-multiplicity}
On $K_4$, we have
\[
\Supp(K_4,\Z_8)=\Supp(K_4,\Z_4\oplus\Z_2),
 \qquad
 \Z_8\not\equiv_{K_4}\Z_4\oplus\Z_2.
\]
Label the vertices of $K_4$ as $v_0,v_1,v_2,v_3$. Four of its seven bonds each isolate a single vertex, whereas the other three separate $V(K_4)$ into pairs and form the set
\[
 \mathcal S=\{\delta_{K_4}(\{v_0,v_i\}):1\le i\le3\}.
\]
Given $b\in Z(K_4,\Gamma)$, relabel the vertices so that $b(v_0)=0$ whenever $b$ vanishes at some vertex, and $b(v_0)+b(v_i)=0$ precisely for $1\le i\le k$, where $0\le k\le3$. If $b(v_0)=0$, then $b$ vanishes at $v_0,\ldots,v_k$ and nowhere else, and the zero-sum condition rules out $k=2$.
Otherwise, $b$ is nonzero at every vertex.
In either case, up to relabeling, $\Bonds(K_4,b)$ depends only on $k$ and on whether $b(v_0)=0$. The following boundaries $(b(v_0),\ldots,b(v_3))$ over $\Z_4$ realize all possibilities:
\[
 \begin{array}{c|cccc}
 k&0&1&2&3\\ \hline
 b(v_0)=0 &(0,1,1,2)&(0,0,1,3)&\text{--}&(0,0,0,0)\\
 b(v_0)\ne0 &(1,1,1,1)&(1,3,2,2)&(1,3,3,1)&(2,2,2,2)
 \end{array}
\]
The embeddings of $\Z_4$ into $\Z_8$ and $\Z_4\oplus\Z_2$ preserve all the zero sets in the table, so $\Supp(K_4,\Z_8)=\Supp(K_4,\Z_4\oplus\Z_2)$.
On the other hand, if $\mathcal S\subseteq\Bonds(K_4,b)$, then $b(v_i)=-b(v_0)$ for $1\le i\le3$, so $0=\sum_{i=0}^3 b(v_i)=-2b(v_0)$. Excluding the zero boundary leaves
\[
 \Bonds(K_4,b)=\mathcal S
 \iff b=(\gamma,\gamma,\gamma,\gamma)\quad\text{for some }\gamma\in\Gamma[2]\setminus\{0\}.
\]
Counting these boundaries we find
\[
 m_{K_4}(\mathcal S;\Gamma)=|\Gamma[2]|-1,
\]
which equals $1$ for $\Z_8$ and $3$ for $\Z_4\oplus\Z_2$.
\end{example}

In \cref{ex:same-support-different-multiplicity}, the three shore equations indexed by $\mathcal S$ admit $|\Gamma[2]|$ solutions, one of which is the zero boundary realizing $\Bonds(K_4)\supsetneq\mathcal S$.
For a general graph $G$ and $\mathcal S\subseteq\Bonds(G)$, we therefore first count the boundaries whose zero set contains $\mathcal S$ rather than equals it:
\[
 n_G(\mathcal S;\Gamma)\coloneqq
 \bigl|\{b\in Z(G,\Gamma):\mathcal S\subseteq\Bonds(G,b)\}\bigr|.
\]
Let $M_G[\mathcal S]$ denote the row submatrix of $M_G$ indexed by $\mathcal S$.
Relations \eqref{eq:boundary-extension} and \eqref{eq:compatible-zero-set} ensure that the map $b\mapsto b_0$ identifies these boundaries with the kernel of $M_G[\mathcal S]$ over $\Gamma$.
Grouping them according to their exact zero sets yields
\begin{equation}
 n_G(\mathcal S;\Gamma)=\bigl|\ker\bigl(M_G[\mathcal S]\colon \Gamma^{V(G)\setminus\{v_0\}}\to \Gamma^{\mathcal S}\bigr)\bigr|
         =\sum_{\mathcal S\subseteq \mathcal T\subseteq\Bonds(G)}m_G(\mathcal T;\Gamma).
 \label{eq:zeta-transform}
\end{equation}
Applying M\"obius inversion on the Boolean lattice of subsets of $\Bonds(G)$, we recover
\begin{equation}
 m_G(\mathcal S;\Gamma)=
 \sum_{\mathcal S\subseteq \mathcal T\subseteq\Bonds(G)}(-1)^{|\mathcal T\setminus \mathcal S|}n_G(\mathcal T;\Gamma).
 \label{eq:mobius-multiplicity}
\end{equation}

\begin{proposition}\label{prop:comparison}
Let $G$ be a connected graph and $\Gamma,\Gamma'$ finite abelian groups of
the same order. Then
\[
 \Gamma\equiv_G \Gamma'
 \iff
 n_G(\mathcal S;\Gamma)=n_G(\mathcal S;\Gamma')\quad\text{for every }\mathcal S\subseteq\Bonds(G).
\]
\end{proposition}
\begin{proof}
In view of \eqref{eq:equiv-multiplicity}, necessity follows from \eqref{eq:zeta-transform} and sufficiency from \eqref{eq:mobius-multiplicity}.
\end{proof}

\subsection{Invariant factors and assigning multiplicities}

To evaluate the kernel size in \eqref{eq:zeta-transform}, set $r_{\mathcal S}\coloneqq\rank_{\mathbb Q}M_G[\mathcal S]$.
The \emph{invariant factors} of $M_G[\mathcal S]$ are the positive diagonal entries of its Smith normal form, ordered by divisibility:
\begin{equation}\label{eq:factor-divisibility}
 d_{\mathcal S,1}\mid d_{\mathcal S,2}\mid\cdots\mid d_{\mathcal S,r_{\mathcal S}}.
\end{equation}
When $\mathcal S=\emptyset$, we have $r_{\mathcal S}=0$.
For $1\le j\le r_{\mathcal S}$, the determinantal divisor formula \cite[Theorem~2.4]{Stanley2016} gives
\begin{equation}\label{eq:determinantal-divisor}
 d_{\mathcal S,1}\cdots d_{\mathcal S,j}
 =\gcd\{|\det D|:D\text{ is a }j\times j\text{ submatrix of }M_G[\mathcal S]\}.
\end{equation}

For integer matrices $M$ and $N$ of the same size, write $M\sim N$ if $N=PMQ$ for some unimodular integer matrices $P$ and $Q$.
We also write $\oplus$ for the direct sum of matrices and $I_s$ for the $s\times s$ identity matrix.
To see that these invariant factors do not depend on the choice of root, fix $v_0,v_1\in V(G)$. For $i\in\{0,1\}$, let $M_i$ be the shore matrix with root $v_i$, and for any zero-sum function $b\colon V(G)\to\Z$, set $b_i=b|_{V(G)\setminus\{v_i\}}$.
From \eqref{eq:boundary-extension}, we have $b_1=Qb_0$ for some integer matrix $Q$, and interchanging the two roots shows that $Q^{-1}$ is also integral.
Passing from $v_0$ to $v_1$ replaces $X_B$ by $X_B^c$ precisely when $v_1\in X_B$, which negates the corresponding shore sum. As $b_0$ is arbitrary, for every $\mathcal S\subseteq\Bonds(G)$ we obtain
\begin{equation}\label{eq:root-change}
 M_1[\mathcal S]Q=D_{\mathcal S}M_0[\mathcal S],
\end{equation}
where $D_{\mathcal S}$ is diagonal, with $(D_{\mathcal S})_{B,B}=-1$ if $v_1\in X_B$ and $1$ otherwise.
Both $Q$ and $D_{\mathcal S}$ are unimodular, so $M_1[\mathcal S]\sim M_0[\mathcal S]$. Therefore, the invariant factors of $M_G[\mathcal S]$ are independent of the root.

\begin{proposition}\label{prop:smith-formula}
Let $G$ be a connected graph and $\Gamma$ a
finite abelian group. For every $\mathcal S\subseteq\Bonds(G)$, we have
\begin{equation}
 n_G(\mathcal S;\Gamma)=|\Gamma|^{|V(G)|-1-r_{\mathcal S}}\prod_{i=1}^{r_{\mathcal S}}|\Gamma[d_{\mathcal S,i}]|
 \label{eq:kernel-smith}
\end{equation}
and
\begin{equation}
 m_G(\mathcal S;\Gamma)=
 \sum_{\mathcal S\subseteq \mathcal T\subseteq\Bonds(G)}(-1)^{|\mathcal T\setminus \mathcal S|}
 |\Gamma|^{|V(G)|-1-r_{\mathcal T}}\prod_{i=1}^{r_{\mathcal T}}|\Gamma[d_{\mathcal T,i}]|.
 \label{eq:smith-multiplicity}
\end{equation}
\end{proposition}

\begin{proof}
Choose unimodular integer matrices $P$ and $Q$ such that
\begin{equation}\label{eq:smith-normal-form}
 PM_G[\mathcal S]Q=
 \begin{bmatrix}
  \operatorname{diag}(d_{\mathcal S,1},\ldots,d_{\mathcal S,r_{\mathcal S}})&0\\
  0&0
 \end{bmatrix}.
\end{equation}
Because $P$ and $Q$ act invertibly on the corresponding powers of $\Gamma$, setting $b_0=Qx$ gives
\[
 M_G[\mathcal S]b_0=0\iff PM_G[\mathcal S]Qx=0\iff d_{\mathcal S,i}x_i=0\quad(1\le i\le r_{\mathcal S}).
\]
Each coordinate $x_i$ ($1\le i\le r_{\mathcal S}$) ranges over $\Gamma[d_{\mathcal S,i}]$, while the remaining coordinates range freely over $\Gamma$. Substituting into \eqref{eq:zeta-transform}, we derive \eqref{eq:kernel-smith}, and inserting \eqref{eq:kernel-smith} into \eqref{eq:mobius-multiplicity} produces \eqref{eq:smith-multiplicity}.
\end{proof}

When $\Gamma$ is cyclic, formulas \eqref{eq:kernel-smith} and
\eqref{eq:smith-multiplicity} follow from Kamiya, Takemura, and Terao
\cite[Lemma~2.1]{KamiyaTakemuraTerao2008} and Chen and Wang
\cite[Theorem~1.1]{ChenWang2012}, respectively.
For arbitrary finite abelian groups, both identities are special cases
of the results of Liu, Tran, and Yoshinaga
\cite[Propositions~3.5--3.6 and Theorem~5.4]{LiuTranYoshinaga2021}.

To specialize \eqref{eq:kernel-smith} to abelian groups of prime-power order, fix a prime $p$ and denote by
\[
 \nu_p(d)\coloneqq\max\{j\in\Z_{\ge0}:p^j\mid d\}
\]
the \emph{$p$-adic valuation} of a positive integer $d$. Every finite abelian $p$-group $\Gamma$ then satisfies
\begin{equation}\label{eq:p-torsion}
 \Gamma[d]=\Gamma[p^{\nu_p(d)}]\qquad(d\ge1).
\end{equation}
Indeed, an element $\gamma\in\Gamma$ of order $p^j$ satisfies
\[
d\gamma=0\iff p^j\mid d\iff j\le\nu_p(d)\iff p^{\nu_p(d)}\gamma=0.
\]
Moreover, if $\Gamma\cong\bigoplus_{i=1}^s\Z_{p^{a_i}}$ with each $a_i\ge1$, then counting the solutions of $p^j\gamma=0$ in each cyclic summand yields
\begin{equation}\label{eq:p-power-count}
 |\Gamma[p^j]|=\prod_{i=1}^s\gcd(p^j,p^{a_i})
 =p^{\sum_{i=1}^s\min\{j,a_i\}}\qquad(j\in\Z_{\ge0}).
\end{equation}
For a general finite abelian group $\Gamma$, write $\Gamma_p$ for its $p$-primary component. Applying \eqref{eq:p-torsion} to each primary component yields
\begin{equation}\label{eq:torsion-product}
 |\Gamma[d]|=\prod_{p\mid d}|\Gamma[p^{\nu_p(d)}]|\qquad(d\ge1).
\end{equation}
Moreover, for every $\mathcal S\subseteq\Bonds(G)$, the kernel of $M_G[\mathcal S]$ over $\Gamma_p$ is the $p$-primary component of its kernel over $\Gamma$. From \eqref{eq:zeta-transform}, we obtain
\begin{equation}\label{eq:primary-kernel}
 n_G(\mathcal S;\Gamma_p)=p^{\nu_p(n_G(\mathcal S;\Gamma))}.
\end{equation}
For fixed $|\Gamma|$, formula \eqref{eq:kernel-smith} expresses $n_G(\mathcal S;\Gamma)$ in terms of the product $\prod_{i=1}^{r_{\mathcal S}}|\Gamma[d_{\mathcal S,i}]|$. We show that the kernel sizes $n_G(\mathcal T;\Gamma)$ for $\mathcal T\subseteq\mathcal S$ determine each factor separately.

\begin{theorem}\label{thm:factor-comparison}
For a connected graph $G$ and finite abelian groups $\Gamma,\Gamma'$ of the same order,
\[
 \Gamma\equiv_G\Gamma'
 \iff
 |\Gamma[d_{\mathcal S,i}]|=|\Gamma'[d_{\mathcal S,i}]|
 \quad\text{for all }\mathcal S\subseteq\Bonds(G)\text{ and }1\le i\le r_{\mathcal S}.
\]
\end{theorem}
\begin{proof}
Sufficiency follows from \eqref{eq:kernel-smith} and \cref{prop:comparison}.
Conversely, suppose $\Gamma\equiv_G\Gamma'$. Fix a prime $p$ and a set $\mathcal S\subseteq\Bonds(G)$ with $r_{\mathcal S}>0$.
With $P$ and $Q$ chosen as in \eqref{eq:smith-normal-form}, the first $j$ columns of $P^{-1}$ are linearly independent modulo $p$ for each $1\le j\le r_{\mathcal S}$. We may therefore choose a set $\mathcal S_j\subseteq\mathcal S$ of $j$ row indices on which these columns form a matrix $D$ with $p\nmid\det D$. Because $d_{\mathcal S,j}\mid d_{\mathcal S,i}$ for $i\ge j$ in view of \eqref{eq:factor-divisibility}, restricting $M_G[\mathcal S]Q$ to the rows in $\mathcal S_j$ yields
\begin{equation}\label{eq:smith-selected-rows}
 M_G[\mathcal S_j]Q
 =\bigl[D\operatorname{diag}(d_{\mathcal S,1},\ldots,d_{\mathcal S,j})
 \quad d_{\mathcal S,j}N\bigr]
\end{equation}
for an integer matrix $N$, with $N=0$ when $j=r_{\mathcal S}$.

For $\Phi\in\{\Gamma_p,\Gamma'_p\}$, the matrix $D$ acts invertibly on $\Phi^j$ via the adjugate identity, as $p\nmid\det D$.
Given $y\in\Phi^{|V(G)|-1-j}$, let $z\in\Phi^j$ be the unique solution of $Dz=-Ny$. For $x\in\Phi^j$, combining \eqref{eq:smith-selected-rows} with \eqref{eq:factor-divisibility} gives
\[
 M_G[\mathcal S_j]Q\begin{bmatrix}x\\y\end{bmatrix}=0
 \iff d_{\mathcal S,i}x_i=d_{\mathcal S,j}z_i
 \iff x_i\in\frac{d_{\mathcal S,j}}{d_{\mathcal S,i}}z_i+\Phi[d_{\mathcal S,i}]
 \quad(1\le i\le j).
\]
As $Q$ is unimodular and $y$ is arbitrary, \eqref{eq:zeta-transform} yields
\begin{equation}\label{eq:selected-kernel}
 n_G(\mathcal S_j;\Phi)
 =|\Phi|^{|V(G)|-1-j}\prod_{i=1}^j|\Phi[d_{\mathcal S,i}]|.
\end{equation}
Setting $\mathcal S_0=\emptyset$, we note from \eqref{eq:zeta-transform} that \eqref{eq:selected-kernel} also holds for $j=0$. Taking successive ratios then yields
\[
 |\Phi[d_{\mathcal S,j}]|
 =|\Phi|\frac{n_G(\mathcal S_j;\Phi)}{n_G(\mathcal S_{j-1};\Phi)}
 \qquad(1\le j\le r_{\mathcal S}).
\]
The right-hand side is the same for $\Phi=\Gamma_p$ and $\Phi=\Gamma'_p$ in view of \cref{prop:comparison}, \eqref{eq:primary-kernel}, and $|\Gamma_p|=|\Gamma'_p|$. Multiplying over $p$ establishes the desired equalities via \eqref{eq:torsion-product}.
\end{proof}

\begin{corollary}\label{cor:cyclic-elementary}
Let $G$ be a connected graph, $p$ a prime, and $a\ge2$ an integer.
\begin{enumerate}[label=\textup{(\roman*)},beginpenalty=10000]
\item If $\Gamma$ is an abelian group of order $p^a$, then $\Z_{p^a}\equiv_G\Gamma$ if and only if either $\Gamma$ is cyclic or
\[
 \nu_p(d_{\mathcal S,i})\notin\{1,\ldots,a-1\}
 \quad\text{for all }\mathcal S\subseteq\Bonds(G)\text{ and }1\le i\le r_{\mathcal S}.
\]
\item $\Z_{p^a}\equiv_G\Z_p^a$ if and only if $\Gamma\equiv_G\Gamma'$ for all abelian groups $\Gamma$ and $\Gamma'$ of order $p^a$.
\end{enumerate}
\end{corollary}

\begin{proof}
\textup{(i)} If $\Gamma$ is cyclic, the assertion is immediate. Otherwise, write
\[
 \Gamma\cong\bigoplus_{i=1}^s\Z_{p^{a_i}},
 \qquad s\ge2,\quad a_i\ge1,\quad\sum_{i=1}^s a_i=a.
\]
For $1\le j<a$, either all $a_i<j$ and the sum below equals $a$, or one term equals $j$ and another is positive. Hence
\[
 \sum_{i=1}^s\min\{j,a_i\}
 \begin{cases}
  >j,&1\le j<a,\\
  =\min\{j,a\},&j=0\text{ or }j\ge a.
 \end{cases}
\]
Consequently, \eqref{eq:p-torsion} and \eqref{eq:p-power-count} imply, for every positive integer $d$,
\[
 |\Gamma[d]|=|\Z_{p^a}[d]|
 \iff \nu_p(d)\notin\{1,\ldots,a-1\}.
\]
The assertion now follows from \cref{thm:factor-comparison}.

\textup{(ii)} Because $\Z_p^a$ is noncyclic, $\Z_{p^a}\equiv_G\Z_p^a$ forces the valuation condition in \textup{(i)}. Applying \textup{(i)} again we deduce $\Gamma\equiv_G\Z_{p^a}\equiv_G\Gamma'$ for all abelian groups $\Gamma$ and $\Gamma'$ of order $p^a$. The converse follows upon taking $\Gamma=\Z_{p^a}$ and $\Gamma'=\Z_p^a$.
\end{proof}

The two groups in \cref{ex:same-support-different-multiplicity} share the same support, yet their assigning multiplicities differ.
By contrast, when comparing an abelian group of order $p^a$ with $\Z_p^a$, checking a single support inclusion suffices.

\begin{theorem}\label{thm:support-rigidity}
Let $G$ be a connected graph and $\Gamma$ an abelian group of order $p^a$ and exponent $p^h$, where $p$ is prime and $a\ge2$. The following statements are equivalent:
\begin{enumerate}[label=\textup{(\roman*)}]
\item $\Supp(G,\Gamma)\subseteq\Supp(G,\Z_p^a)$.
\item $\Gamma\equiv_G\Z_p^a$.
\item No invariant factor $d$ of any row submatrix of $M_G$ satisfies $0<\nu_p(d)<h$.
\end{enumerate}
\end{theorem}
\begin{proof}
To prove \textup{(i)}$\Leftrightarrow$\textup{(ii)}, observe first that $\Gamma\equiv_G\Z_p^a$ implies $\Supp(G,\Gamma)=\Supp(G,\Z_p^a)$ by \eqref{eq:zero-set-multiplicity} and \eqref{eq:equiv-multiplicity}.
Conversely, suppose $\Supp(G,\Gamma)\subseteq\Supp(G,\Z_p^a)$ and fix $\mathcal S\subseteq\Bonds(G)$.
We identify $\Z_p$ with the additive group of the field $\mathbb F_p$. Choose $\mathcal S_0\subseteq\mathcal S$ such that the corresponding rows form a basis of the row space of $M_G[\mathcal S]$ over $\mathbb F_p$.
For $b\in Z(G,\Z_p^a)$, the choice of $\mathcal S_0$ and \eqref{eq:compatible-zero-set} imply
\[
 \mathcal S_0\subseteq\Bonds(G,b)\iff \mathcal S\subseteq\Bonds(G,b).
\]
This equivalence depends only on $\Bonds(G,b)$, so it holds for every $b\in Z(G,\Gamma)$ in view of \textup{(i)}. Because $M_G[\mathcal S_0]$ has full row rank modulo $p$, we have $r_{\mathcal S_0}=|\mathcal S_0|$, and \eqref{eq:determinantal-divisor} ensures that $p\nmid d_{\mathcal S_0,i}$ for $1\le i\le|\mathcal S_0|$. Combining \eqref{eq:kernel-smith} with \eqref{eq:p-torsion}, we obtain
\[
 n_G(\mathcal S;\Phi)=n_G(\mathcal S_0;\Phi)
 =p^{a(|V(G)|-1-|\mathcal S_0|)}
 \qquad(\Phi\in\{\Gamma,\Z_p^a\}).
\]
It now follows from \cref{prop:comparison} that $\Gamma\equiv_G\Z_p^a$.

Turning to \textup{(ii)}$\Leftrightarrow$\textup{(iii)}, let $d$ be a positive integer. Both $\Gamma[d]$ and $\Z_p^a[d]$ are trivial when $p\nmid d$, whereas if $p\mid d$, then
\[
 |\Gamma[d]|=|\Z_p^a[d]|
 \iff |\Gamma[d]|=p^a
 \iff p^h\mid d.
\]
\Cref{thm:factor-comparison} therefore completes the proof.
\end{proof}

\section{Connected minors and blocks}\label{sec:graph-operations}

We show that $\Gamma\equiv_G\Gamma'$ is preserved under taking connected minors and can be tested on nonsingular square row submatrices of $M_G$ or on the individual blocks of $G$.

\subsection{Connected minors}\label{sec:minor-lift}
For $A\subseteq E(G)$, write $G/A$ for the graph obtained by contracting the edges in $A$. Unless stated otherwise, we discard the resulting loops and retain parallel edges.
Let $H$ be a connected minor of $G$, and fix a model of $H$ in $G$ with branch sets $V_w$ for $w\in V(H)$.
Since $G$ is connected, we may enlarge these sets to a partition of $V(G)$ by successively adjoining an unassigned vertex to an adjacent branch set.
Then taking the union of a spanning tree of each $G[V_w]$ produces a forest $F$ such that, for some $E_0\subseteq E(G/E(F))$,
\begin{equation}\label{eq:minor-forest}
 H=(G/E(F))-E_0,\qquad
 |E(F)|=\sum_{w\in V(H)}(|V_w|-1)=|V(G)|-|V(H)|.
\end{equation}
\begin{lemma}\label{lem:minor-matrix}
Let $H$ be a connected minor of a connected graph $G$, and set $c=|V(G)|-|V(H)|$.
For every $\mathcal S\subseteq\Bonds(H)$, there exists $\mathcal S'\subseteq\Bonds(G)$
such that $M_G[\mathcal S']\sim M_H[\mathcal S]\oplus I_c$.
\end{lemma}
\begin{proof}
Using \eqref{eq:minor-forest}, it suffices to treat connected spanning subgraphs and single edge contractions. We may choose the roots at each step via \eqref{eq:root-change}.
If $H$ is a spanning subgraph of $G$, then $\Lambda(H)\subseteq\Lambda(G)$ from \eqref{eq:shores}, so for a common root $M_H$ is a row submatrix of $M_G$.

Next, suppose $H=G/e$ with $e=uv$, and root $G$ at $u$ and $H$ at the contracted vertex. For $B\in\mathcal S$, the induced subgraph $G[X_B]=H[X_B]$ is connected. Replacing the contracted vertex in the other shore by the edge $uv$ preserves connectivity, so $X_B$ is a shore of $G$ avoiding $u$ and $v$.
Now let $X$ be the vertex set of the component of $G-u$ containing $v$. Because every other component contains a neighbor of $u$, the set $X$ is a shore by \eqref{eq:shores}. Setting $\mathcal S'=\{\delta_G(X_B):B\in\mathcal S\}\cup\{\delta_G(X)\}$, we observe that among these shores, only $X$ contains $v$. With its row and the column for $v$ last, \eqref{eq:shore-matrix} implies
\[
 M_G[\mathcal S']
 =\begin{bmatrix}M_H[\mathcal S]&0\\ *&1\end{bmatrix}
 \sim M_H[\mathcal S]\oplus I_1.
\]
Reversing the $c$ contractions in \eqref{eq:minor-forest} thus adds the direct summand $I_c$.
\end{proof}

\begin{proposition}\label{thm:minor-monotonicity}
Let $H$ be a connected minor of a connected graph $G$. For any finite abelian groups $\Gamma$ and $\Gamma'$ of the same order, if $\Gamma\equiv_G\Gamma'$, then $\Gamma\equiv_H\Gamma'$.
\end{proposition}
\begin{proof}
For each $\mathcal S\subseteq\Bonds(H)$, choose $\mathcal S'$ as in \cref{lem:minor-matrix}. Unimodular transformations and direct sums with identity matrices preserve kernel sizes, so \eqref{eq:zeta-transform} yields the outer equalities below. The middle equality follows from $\Gamma\equiv_G\Gamma'$ and \cref{prop:comparison}:
\[
 n_H(\mathcal S;\Gamma)
 =n_G(\mathcal S';\Gamma)
 =n_G(\mathcal S';\Gamma')
 =n_H(\mathcal S;\Gamma').
\]
Another application of \cref{prop:comparison} shows that $\Gamma\equiv_H\Gamma'$.
\end{proof}

Taking $H=K_1$ and $\mathcal S=\emptyset$ in \cref{lem:minor-matrix} yields $\mathcal S'\subseteq\Bonds(G)$ with $M_G[\mathcal S']\sim I_{|V(G)|-1}$. Hence
\begin{equation}\label{eq:shore-rank}
 \rank_{\mathbb F_p}M_G=|V(G)|-1\qquad\text{for every prime }p.
\end{equation}
\begin{proposition}\label{prop:square-comparison}
Let $G$ be a connected graph and $\Gamma,\Gamma'$ finite abelian groups of the same order. Then $\Gamma\equiv_G\Gamma'$ if and only if $n_G(\mathcal S;\Gamma)=n_G(\mathcal S;\Gamma')$
for every $\mathcal S\subseteq\Bonds(G)$ with $|\mathcal S|=|V(G)|-1$ and $\det M_G[\mathcal S]\ne0$.
\end{proposition}
\begin{proof}
Necessity follows from \cref{prop:comparison}. For sufficiency, fix a prime $p$, and note by \eqref{eq:primary-kernel} that the assumed equalities remain valid over $\Gamma_p$ and $\Gamma'_p$. Given $\mathcal S\subseteq\Bonds(G)$ with $r_{\mathcal S}>0$, take $j=r_{\mathcal S}$ in \eqref{eq:smith-selected-rows}, so $N=0$ and $p\nmid\det D$. The last $|V(G)|-1-j$ columns of $M_GQ$ vanish on the rows indexed by $\mathcal S_j$ and are linearly independent modulo $p$ by \eqref{eq:shore-rank} and the unimodularity of $Q$. We may therefore extend $\mathcal S_j$ to a set $\mathcal T$ of $|V(G)|-1$ bonds such that
\[
 M_G[\mathcal T]Q=
 \begin{bmatrix}
 D\operatorname{diag}(d_{\mathcal S,1},\ldots,d_{\mathcal S,j})&0\\
 *&E
 \end{bmatrix},
 \qquad p\nmid\det E.
\]
Taking $\mathcal T=\mathcal S_j$ (with empty trailing blocks) when $j=|V(G)|-1$, we obtain a nonsingular matrix $M_G[\mathcal T]$ in either case.

For $\Phi\in\{\Gamma_p,\Gamma'_p\}$, the invertibility of $D$ on $\Phi^j$ reduces the first $j$ equations of $M_G[\mathcal T]Qx=0$ to $x_i\in\Phi[d_{\mathcal S,i}]$ for $1\le i\le j$. When $j<|V(G)|-1$, the remaining equations determine the other coordinates uniquely because $p\nmid\det E$. The unimodularity of $Q$, together with \eqref{eq:kernel-smith} and \eqref{eq:zeta-transform}, yields
\[
 n_G(\mathcal S;\Phi)
 =|\Phi|^{|V(G)|-1-j}\prod_{i=1}^j|\Phi[d_{\mathcal S,i}]|
 =|\Phi|^{|V(G)|-1-j}n_G(\mathcal T;\Phi).
\]
Because $|\Gamma_p|=|\Gamma'_p|$ and $M_G[\mathcal T]$ is nonsingular, the hypothesis implies
\[
 n_G(\mathcal S;\Gamma_p)=n_G(\mathcal S;\Gamma'_p).
\]
On the other hand, when $r_{\mathcal S}=0$, this equality holds directly from \eqref{eq:kernel-smith}. Multiplying over all primes via \eqref{eq:primary-kernel} and applying \cref{prop:comparison} complete the proof.
\end{proof}

\subsection{Block factorization}\label{sec:block-factorization}
A \emph{block} of $G$ is a maximal connected subgraph with no cut vertex.
Let $G_1,\ldots,G_s$ be the blocks of $G$ containing an edge.
Each edge of $G$ belongs to a unique block, and a set of edges is a bond of $G$ precisely when it is a bond of some $G_i$ \cite[Lemma~3.1.2(ii) and footnote~5 on p.~116]{Diestel2025}. Therefore the bond set decomposes as the disjoint union
\begin{equation}\label{eq:block-bonds}
 \Bonds(G)=\bigsqcup_{i=1}^s\Bonds(G_i).
\end{equation}
For each $\mathcal S\subseteq\Bonds(G)$, set $\mathcal S_i=\mathcal S\cap\Bonds(G_i)$ for $1\le i\le s$.

\begin{proposition}\label{prop:block-factorization}
For every connected graph $G$ and every $\mathcal S\subseteq\Bonds(G)$, we have
\begin{equation}\label{eq:block-rows}
 M_G[\mathcal S]\sim\bigoplus_{i=1}^s M_{G_i}[\mathcal S_i].
\end{equation}
Moreover, for every finite abelian group $\Gamma$,
\begin{equation}\label{eq:block-multiplicity}
 m_G(\mathcal S;\Gamma)=\prod_{i=1}^s m_{G_i}(\mathcal S_i;\Gamma).
\end{equation}
In particular, $\mathcal S\in\Supp(G,\Gamma)$ if and only if $\mathcal S_i\in\Supp(G_i,\Gamma)$ for every $1\le i\le s$.
\end{proposition}
\begin{proof}
We proceed by induction on $s$, choosing the roots freely in view of \eqref{eq:root-change}. For $s=0$, the matrices are empty and $m_G(\emptyset;\Gamma)=1$. For $s=1$, we have $G=G_1$, so the assertions are immediate. Now suppose $s\ge2$, and decompose $G$ at a cut vertex $v$ into two connected subgraphs $H_1$ and $H_2$, each containing an edge, with $V(H_1)\cap V(H_2)=\{v\}$. Because any connected subgraph meeting both $H_1-v$ and $H_2-v$ has $v$ as a cut vertex, the blocks of $G$ are precisely those of $H_1$ and $H_2$. Rooting $G$, $H_1$, and $H_2$ at $v$, we observe that for $i\in\{1,2\}$ and each $B\in\Bonds(H_i)$, the component of $H_i-B$ avoiding $v$ remains a component of $G-B$. Ordering the rows and columns by subgraph, we therefore obtain from \eqref{eq:block-bonds} and \eqref{eq:shore-matrix}
\[
 \Bonds(G)=\Bonds(H_1)\sqcup\Bonds(H_2),\qquad
 M_G=M_{H_1}\oplus M_{H_2}.
\]
Restricting to the rows in $\mathcal S$ and applying the induction hypothesis yields \eqref{eq:block-rows}. In view of \eqref{eq:boundary-extension}, the coordinates outside $v$ determine a boundary on $G$ or, equivalently, a pair of boundaries on $H_1$ and $H_2$. Since $M_G$ acts componentwise in these coordinates, \eqref{eq:compatible-zero-set} and \eqref{eq:zero-set-multiplicity} imply
\[
 m_G(\mathcal S;\Gamma)=\prod_{j=1}^{2}m_{H_j}(\mathcal S\cap\Bonds(H_j);\Gamma)=\prod_{i=1}^{s}m_{G_i}(\mathcal S_i;\Gamma),
\]
where the last equality follows from the induction hypothesis.
\end{proof}
\begin{corollary}\label{cor:block-equivalence}
Let $G$ be a connected graph and $\Gamma,\Gamma'$ finite abelian groups of the same order. Then $\Gamma\equiv_G \Gamma'$ if and only if $\Gamma\equiv_{G_i}\Gamma'$ for every block $G_i$ of $G$ containing an edge.
\end{corollary}
\begin{proof}
Because every block of $G$ is a connected minor of $G$, necessity follows from \cref{thm:minor-monotonicity}. Sufficiency is immediate from \eqref{eq:equiv-multiplicity} and \eqref{eq:block-multiplicity}.
\end{proof}
\section{Excluded-minor characterizations}\label{sec:classifications}
To prove the necessity of the excluded-minor conditions in \cref{thm:outerplanar-rigidity,thm:binary-torsion-classification}, we construct assignings whose multiplicities count elements of order two or three. Our proof of sufficiency in \cref{thm:binary-torsion-classification} relies on the block decomposition \eqref{eq:block-rows} and on plane duality.

\subsection{Proof of \texorpdfstring{\cref{thm:outerplanar-rigidity}}{Theorem A}}

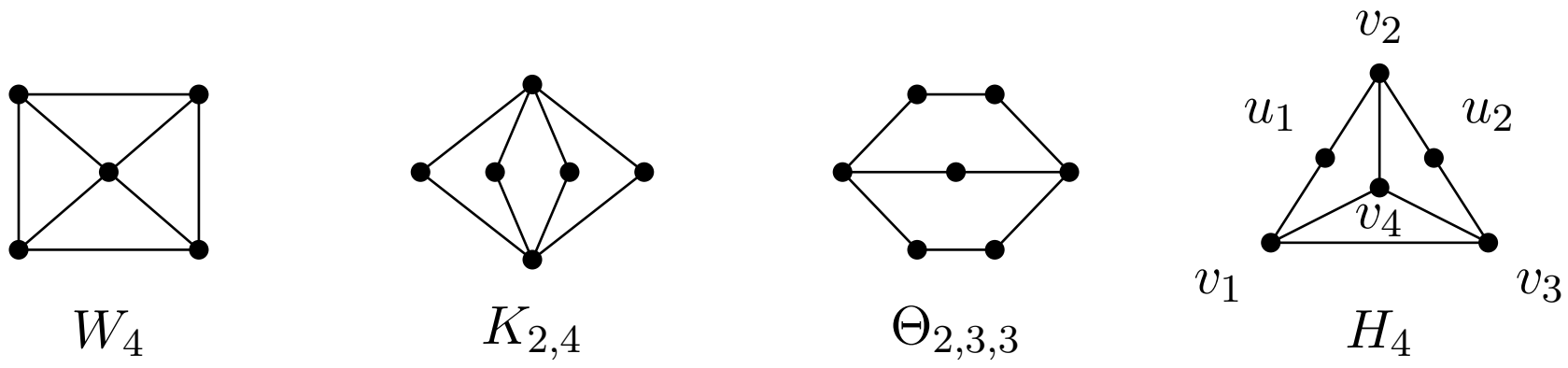
\begin{figure}[!htbp]
\centering
\begin{tikzpicture}[
  x=11mm,y=10mm,
  vtx/.style={circle,fill,inner sep=1.4pt},
  every path/.style={line width=0.5pt}
]
\begin{scope}
  \draw (-.58,-.55)--(.58,-.55)--(.58,.55)--(-.58,.55)--cycle;
  \foreach \x in {-.58,.58}
    \foreach \y in {-.55,.55} {
      \draw (0,0)--(\x,\y);
      \node[vtx] at (\x,\y) {};
    }
  \node[vtx] at (0,0) {};
  \node at (0,-1.14) {$W_4$};
\end{scope}
\begin{scope}[xshift=30mm]
  \foreach \x in {-.72,-.24,.24,.72} {
    \draw (0,.62)--(\x,0)--(0,-.62);
    \node[vtx] at (\x,0) {};
  }
  \node[vtx] at (0,.62) {};
  \node[vtx] at (0,-.62) {};
  \node at (0,-1.14) {$K_{2,4}$};
\end{scope}
\begin{scope}[xshift=60mm]
  \draw (-.73,0)--(-.25,.55)--(.25,.55)--(.73,0);
  \draw (-.73,0)--(.73,0);
  \draw (-.73,0)--(-.25,-.55)--(.25,-.55)--(.73,0);
  \foreach \x/\y in {-.73/0,.73/0,0/0,-.25/.55,.25/.55,-.25/-.55,.25/-.55}
    \node[vtx] at (\x,\y) {};
  \node at (0,-1.14) {$\Theta_{2,3,3}$};
\end{scope}
\begin{scope}[xshift=90mm]
  \coordinate (v1) at (-.70,-.50);
  \coordinate (v2) at (0,.70);
  \coordinate (v3) at (.70,-.50);
  \coordinate (v4) at (0,-.11);
  \draw (v1)--(v2)--(v3)--cycle;
  \draw (v1)--(v4)--(v2) (v3)--(v4);
  \node[vtx,label=below left:$v_1$] at (v1) {};
  \node[vtx,label=above:$v_2$] at (v2) {};
  \node[vtx,label=below right:$v_3$] at (v3) {};
  \node[vtx] at (v4) {};
  \node[anchor=north,inner sep=0pt,yshift=-3.2pt] at (v4) {$v_4$};
  \node[vtx,label=above left:$u_1$] at (-.35,.10) {};
  \node[vtx,label=above right:$u_2$] at (.35,.10) {};
  \node at (0,-1.14) {$H_4$};
\end{scope}
\end{tikzpicture}
\caption{The four excluded minors in \cref{thm:binary-torsion-classification}.
In $H_4$, the edges $v_1v_2$ and $v_2v_3$ of $K_4$ are subdivided by $u_1$ and $u_2$, respectively.}
\label{fig:odd-obstructions}
\end{figure}

According to \cite[Theorem~1]{ChartrandHarary1967} and \cite[Proposition~1.7.3]{Diestel2025}, the excluded minors for outerplanarity are $K_4$ and $K_{2,3}$.
We seek a square row submatrix of $M_H$ with determinant $\pm2$ for $H\in\{K_4,K_{2,3}\}$ and $\pm3$ for $H\in\mathcal F$ (see \cref{fig:odd-obstructions}).
The next lemma reduces this task to finding a square submatrix with the required determinant.

\begin{lemma}\label{lem:shore-completion}
For any root of a connected graph $G$, every nonsingular square submatrix $D$ of $M_G$ extends to a square row submatrix $M_G[\mathcal S]$ with $|\det M_G[\mathcal S]|=|\det D|$.
\end{lemma}
\begin{proof}
Let $\mathcal S_0$ index the rows of $D$ and $W$ the omitted columns. For each $v\in W$, append to $M_G[\mathcal S_0]$ the unit row $\mathbf e_v^\top$ with its $1$ in column $v$. With these columns placed last in the same order,
\[
 \det\begin{bmatrix}D&*\\0&I_{|W|}\end{bmatrix}=\det D\ne0.
\]
To express $\mathbf e_v^\top$ in terms of rows of $M_G$, note that for each $v\in W$, every component $H$ of $G-v$ contains a neighbor of $v$, so $G-V(H)$ is connected and $\delta_G(V(H))$ is a bond in view of \eqref{eq:shores}. Denote its row in $M_G$ by $\mathbf r_{v,H}$. If $H_0$ is the component containing the root, then $V(G)\setminus V(H_0)=\{v\}\sqcup\bigsqcup_{H\ne H_0}V(H)$. From \eqref{eq:shore-matrix}, we obtain
\[
 \mathbf e_v^\top=\mathbf r_{v,H_0}-\sum_{H\ne H_0}\mathbf r_{v,H}.
\]

Now expand the determinant by multilinearity in the appended rows. Each term selects one row $\mathbf r_{v,H_v}$ for each $v\in W$. In any nonzero term, all rows are distinct, and we denote their index set by $\mathcal S=\mathcal S_0\sqcup\{\delta_G(V(H_w)):w\in W\}$.
Next, fix $v\in W$ and set $G_H=G[V(H)\cup\{v\}]$ for each component $H$ of $G-v$. Because $G=\bigcup_H G_H$ and distinct $G_H$ meet only at $v$, applying \eqref{eq:block-bonds} and \eqref{eq:block-rows} to $G$ and each $G_H$ yields
\[
 M_G[\mathcal S]\sim\bigoplus_H M_{G_H}[\mathcal S\cap\Bonds(G_H)].
\]
As $M_G[\mathcal S]$ is nonsingular, each summand is square, so $|\mathcal S\cap\Bonds(G_H)|=|V(G_H)|-1=|V(H)|$.
For $w\in W\setminus\{v\}$, every edge of $\delta_G(V(H_w))$ is incident with $w$, so $\delta_G(V(H_w))\in\Bonds(G_H)$ precisely when $w\in V(H)$. In addition, $\delta_G(V(H_v))\in\Bonds(G_H)$ precisely when $H=H_v$. Consequently,
\[
 |\mathcal S_0\cap\Bonds(G_H)|+|W\cap V(H)|
 =\begin{cases}
 |V(H)|-1,&H=H_v,\\
 |V(H)|,&H\ne H_v.
 \end{cases}
\]
Therefore, $\mathcal S_0$ and $W$ determine each $H_v$. Because the expansion sums to $\det D\ne0$, exactly one term is nonzero. As its coefficient is $\pm1$ and its matrix $M_G[\mathcal S]$ contains $D$ by construction, we conclude that
\[
 |\det M_G[\mathcal S]|=|\det D|.\qedhere
\]
\end{proof}

We now apply \cref{lem:shore-completion} to construct the required submatrices for $\{K_4,K_{2,3}\}\cup\mathcal F$. Throughout, we write $J_s$ for the $s\times s$ all-ones matrix and $\mathbf{1}_s$ for the column vector of $s$ ones.
For $s\ge2$, the matrix $J_s-I_s$ has eigenvalue $s-1$ on $\langle\mathbf1_s\rangle$ and $-1$ on $\mathbf1_s^\perp$. Hence
\begin{equation}\label{eq:all-ones-determinant}
 |\det(J_s-I_s)|=s-1.
\end{equation}

\begin{lemma}\label{lem:obstruction-determinants}
For each $H\in\{K_4,K_{2,3}\}\cup\mathcal F$, there exists
$\mathcal S\subseteq\Bonds(H)$ with $|\mathcal S|=|V(H)|-1$ such that
\[
 |\det M_H[\mathcal S]|=
 \begin{cases}
  2,&H\in\{K_4,K_{2,3}\},\\
  3,&H\in\mathcal F.
 \end{cases}
\]
\end{lemma}
\begin{proof}
In view of \eqref{eq:root-change}, we may choose the root freely.
For $t\in\{3,4\}$, denote the two vertices of degree $t$ in $K_{2,t}$ by $v_0$ and $w_0$.
Similarly, write $w_1v_0w_2$ for the shortest path between the two vertices of degree three in $\Theta_{2,3,3}$.
Finally, with $H_4$ labeled as in \cref{fig:odd-obstructions}, select the root $v$ and the set $W$ as follows:
\[
 \begin{array}{c|cccccc}
 H & K_4 & K_{2,3} & W_4 & K_{2,4} & \Theta_{2,3,3} & H_4\\ \hline
 v & \text{any vertex} & v_0 & \text{hub} & v_0 & v_0 & v_4\\
 W & \emptyset & \{w_0\} & \emptyset & \{w_0\} & \{w_1,w_2\} & \{v_2\}\\
 H-v & C_3 & K_{1,3} & C_4 & K_{1,4} & C_6 & C_5
 \end{array}
\]
Set $U=V(H)\setminus(\{v\}\cup W)$ and $k=|U|$, so that $k=3$ for $H\in\{K_4,K_{2,3}\}$ and $k=4$ for $H\in\mathcal F$.
For each $u\in U$, take $P_u=vu$ if $uv\in E(H)$. Otherwise, $u$ and $v$ have a unique common neighbor $w$ in $W$, and we take $P_u=vwu$.
The graph $H-V(P_u)$ is connected because it is obtained from $H-v$ by deleting a leaf of a star or one or two consecutive vertices of a cycle.
Accordingly, $X_u=V(H)\setminus V(P_u)$ is a shore avoiding $v$ from \eqref{eq:shores}. Since $X_u\cap U=U\setminus\{u\}$, the corresponding rows restricted to $U$ form $J_k-I_k$.
Applying \cref{lem:shore-completion} and \eqref{eq:all-ones-determinant} with $s=k$ provides a square row submatrix $M_H[\mathcal S]$ with
\[
 |\det M_H[\mathcal S]|=|\det(J_k-I_k)|=k-1.\qedhere
\]
\end{proof}

The following criterion converts the determinants in \cref{lem:obstruction-determinants} into assigning multiplicities. We allow arbitrary orders $d\ge2$ for the applications in \cref{sec:wheels,sec:questions}.

\begin{lemma}\label{lem:exact-order}
Let $G$ be a connected graph, $\mathcal S\subseteq\Bonds(G)$, and $d\ge2$ an integer. Fix integers $a_v$ indexed by $V(G)$ such that, for every finite abelian group $\Gamma$, the map
\[
 \Gamma[d]\to\{b\in Z(G,\Gamma):\mathcal S\subseteq\Bonds(G,b)\},
 \qquad \gamma\mapsto b^{(\gamma)}=(a_v\gamma)_{v\in V(G)}
\]
is bijective. Set $\alpha=\alpha_{G,b^{(1)}}$ over $\Z_d$. The following statements are equivalent:
\begin{enumerate}[label=\textup{(\roman*)}]
\item For each prime $p\mid d$, some shore sum of $b^{(1)}$ has order $p$.
\item For every finite abelian group $\Gamma$, we have $\widetilde m_G(\alpha;\Gamma)=|\{\gamma\in\Gamma:\operatorname{ord}(\gamma)=d\}|$.
\end{enumerate}
\end{lemma}
\begin{proof}
For $\gamma\in\Gamma[d]$, let $\varphi_\gamma\colon\Z_d\to\Gamma$ be the homomorphism defined by $\varphi_\gamma(j)=j\gamma$. Since $b^{(\gamma)}=\varphi_\gamma\circ b^{(1)}$, we have
\[
 \sum_{v\in X}b^{(\gamma)}(v)=0
 \iff \sum_{v\in X}b^{(1)}(v)\in\ker\varphi_\gamma
 \qquad(X\in\Lambda(G)).
\]

Suppose \textup{(i)} holds. If $\ker\varphi_\gamma$ is nontrivial, it contains the unique subgroup $(d/p)\Z_d$ of $\Z_d$ of order $p$ for some prime $p\mid d$, and hence a nonzero shore sum of $b^{(1)}$. Equation \eqref{eq:induced-assigning} therefore implies
\[
 \alpha_{G,b^{(\gamma)}}=\alpha
 \iff \ker\varphi_\gamma=\{0\}
 \iff \operatorname{ord}(\gamma)=d.
\]
Moreover, every $b\in Z(G,\Gamma)$ inducing $\alpha$ satisfies
\[
 \mathcal S\subseteq\Bonds(G,b^{(1)})=\Bonds(G,b).
\]
Using the assumed bijection and \eqref{eq:assigning-multiplicity}, we obtain
\[
 \widetilde m_G(\alpha;\Gamma)
 =|\{\gamma\in\Gamma[d]:\alpha_{G,b^{(\gamma)}}=\alpha\}|
 =|\{\gamma\in\Gamma:\operatorname{ord}(\gamma)=d\}|.
\]

Conversely, assume \textup{(ii)} and suppose that for some prime $p\mid d$ no shore sum of $b^{(1)}$ has order $p$. Let $\pi\colon\Z_d\to\Z_{d/p}$ be the natural projection. Since every nonzero element of $\ker\pi=(d/p)\Z_d$ has order $p$, we obtain
\[
 \alpha_{G,\pi\circ b^{(1)}}=\alpha,\qquad
 \widetilde m_G(\alpha;\Z_{d/p})\ge1,
\]
contradicting \textup{(ii)} because $\Z_{d/p}$ has no element of order $d$.
\end{proof}

Suppose $G$ has a minor $H\in\{K_4,K_{2,3}\}\cup\mathcal F$, and set $p=2$ for $H\in\{K_4,K_{2,3}\}$ and $p=3$ for $H\in\mathcal F$. We claim that some assigning $\alpha$ of $G$ satisfies
\begin{equation}\label{eq:obstruction-kernel}
 \widetilde m_G(\alpha;\Gamma)=|\Gamma[p]|-1
 \qquad\text{for every finite abelian group $\Gamma$.}
\end{equation}
Combining \cref{lem:minor-matrix,lem:obstruction-determinants}, we find $\mathcal S\subseteq\Bonds(G)$ such that $|\mathcal S|=|V(G)|-1$ and $|\det M_G[\mathcal S]|=p$. Because $p$ is prime, \eqref{eq:determinantal-divisor} and \eqref{eq:smith-normal-form} yield
\[
 PM_G[\mathcal S]Q=I_{|V(G)|-2}\oplus[p]
\]
for some unimodular integer matrices $P$ and $Q$. Both act invertibly on $\Gamma^{|V(G)|-1}$, so
\[
 M_G[\mathcal S]b_0=0
 \iff b_0=Q(0,\ldots,0,\gamma)^\top
 \quad\text{for a unique }\gamma\in\Gamma[p].
\]
Extending the last column of $Q$ to an integer vector $(a_v)_{v\in V(G)}$ via \eqref{eq:boundary-extension}, we see from \eqref{eq:compatible-zero-set} that the map $\gamma\mapsto b^{(\gamma)}=(a_v\gamma)_{v\in V(G)}$ is the required bijection for $d=p$.
Over $\mathbb F_p$, $M_GQ$ has full column rank in view of \eqref{eq:shore-rank} and the unimodularity of $Q$. Its last column $M_Gb_0^{(1)}$ is therefore nonzero.
Consequently, some shore sum of $b^{(1)}$ has order $p$, and \cref{lem:exact-order} establishes \eqref{eq:obstruction-kernel}.

\begin{proof}[Proof of \cref{thm:outerplanar-rigidity}]
To prove \textup{(i)}$\Rightarrow$\textup{(ii)}, suppose $G$ is outerplanar. The case $G=K_1$ is immediate, so assume $G\ne K_1$.
In an outerplane embedding of $G$, traverse the boundary of the outer face once starting at $v_0$ and list the remaining vertices $v_1,\ldots,v_{|V(G)|-1}$ in order of first visit.
For each $B\in\Bonds(G)$, the dual edges of $B$ form a cycle $B^*$ \cite[Theorem~10.16(b)]{BondyMurty2008}, which is a loop if $B$ consists of a bridge.
The boundary walk visits both shores of $B$, so the vertex dual to the outer face lies on $B^*$. Because this vertex has degree two in $B^*$, the walk traverses edges of $B$ exactly twice. As $v_0\notin X_B$, all visits to $X_B$ are consecutive. Hence
\[
 X_B=\{v_i,v_{i+1},\ldots,v_j\}
 \qquad\text{for some }1\le i\le j<|V(G)|.
\]
It follows from \eqref{eq:shore-matrix} that the ones in each row of $M_G$ are consecutive in this column order, and every submatrix inherits this property.
Now let $D=[\mathbf c_1,\ldots,\mathbf c_k]$ be a nonsingular $k\times k$ submatrix of $M_G$, and set $\mathbf c_{k+1}=\mathbf0$. Taking successive column differences from left to right produces
\[
 D'=[\mathbf c_i-\mathbf c_{i+1}]_{i=1}^k,
 \qquad \det D'=\det D.
\]
Each row of $D'$ contains at most one $1$ and at most one $-1$, with all other entries zero.
Consequently, every nonsingular square submatrix of $D'$ of positive order has a row with exactly one nonzero entry, since otherwise its columns would sum to zero.
Expanding successively along such rows yields $|\det D|=|\det D'|=1$, proving \textup{(ii)}.

Under \textup{(ii)}, every nonsingular square row submatrix $M_G[\mathcal S]$ is unimodular, so $n_G(\mathcal S;\Gamma)=1$ for every finite abelian group $\Gamma$ from \eqref{eq:zeta-transform}. Applying \cref{prop:square-comparison} therefore establishes \textup{(iii)}, which in turn implies \textup{(iv)}. Finally, for \textup{(iv)}$\Rightarrow$\textup{(i)}, if $G$ is not outerplanar, then it has a $K_4$ or $K_{2,3}$ minor. Evaluating \eqref{eq:obstruction-kernel} at $p=2$, we find an assigning $\alpha$ of $G$ satisfying
\[
 \widetilde m_G(\alpha;\Z_4)=1<3=\widetilde m_G(\alpha;\Z_2^2),
\]
which contradicts \textup{(iv)}.
\end{proof}

\subsection[Plane duality and the structure of blocks]{Plane duality and the structure of blocks}
The proofs of \cref{thm:binary-torsion-classification,thm:group-connectivity} use the following description of bridgeless blocks with no minor in $\mathcal F'$. A \emph{dipole} consists of two vertices joined by one or more edges, and a cycle of length two is called a \emph{digon}. An \emph{extrusion} chooses two adjacent vertices $u$ and $v$, moves the $v$-ends of a nonempty set of $uv$-edges to a new vertex $v'$, and adds the edge $vv'$ \cite[Section~4]{RybnikovZaslavsky2006}.

We record an observation on parallel edges. Suppose $uv$ has multiplicity $s\ge2$ in a loopless plane block $H$ on at least three vertices such that $H-\{u,v\}$ is connected.
Then all other edges have their interiors in one face of the $s$-edge dipole, while its other $s-1$ faces are digons.
Moreover, both $u$ and $v$ have neighbors in $H-\{u,v\}$, so retaining just one $uv$-edge leaves it on a cycle. Restoring the remaining $s-1$ edges then replaces its dual by a path of length $s$ whose internal vertices have degree two. Writing $C_s(\ell_1,\ldots,\ell_s)$ for the graph obtained from the cycle $C_s$ by giving its edges multiplicities $\ell_1,\ldots,\ell_s$ in cyclic order, we note that the following duals are independent of the plane embedding up to isomorphism:
\[
 \renewcommand{\arraystretch}{1.2}
 \begin{array}{c|ccc}
 H & W_4 & C_4(2,2,2,2) & C_3(3,3,2)\\ \hline
 H^* & W_4 & K_{2,4} & \Theta_{2,3,3}
 \end{array}
\]

\begin{lemma}\label{lem:dual-blocks}
Let $G$ be a bridgeless block with at least one edge and no minor in $\mathcal F'$. Then at least one of the following holds:
\begin{enumerate}[label=\textup{(\roman*)}]
\item $G$ is a cycle, $\Theta_{2,2,k}$ for some $k\ge2$, $W(2,2,\ell)$ for $\ell\in\{1,2\}$, or a graph obtained from $K_4$ by replacing two opposite edges by paths of positive lengths.
\item There is an edge $e=uv$ such that $\Lambda(G-e)=\Lambda(G)$ and $G-e$ contains a path from $u$ to $v$ whose internal vertices have degree two in $G$.
\end{enumerate}
\end{lemma}

\begin{proof}
Since $W_4$ is a subgraph of $K_5$ and $K_{3,3}/e\cong W_4$ for every $e\in E(K_{3,3})$, the graph $G$ is planar by Wagner's theorem \cite[Theorem~10.32]{BondyMurty2008}.
Fix a plane embedding of $G$. We first show that $G^*$ has no minor in $\{W_4,C_4(2,2,2,2),C_3(3,3,2)\}$. Suppose to the contrary that $G^*$ has such a minor $H$. Write $H=(G^*/E(F))-E_0$ as in \eqref{eq:minor-forest}, retaining any loops created by the contractions until the deletion of $E_0$. Because $F$ is a forest and $H$ is a connected spanning subgraph of $G^*/E(F)$, no loop is contracted and no bridge is deleted. Identifying each edge with its dual, we obtain from deletion--contraction duality \cite[Propositions~10.12--10.13]{BondyMurty2008}
\[
 H^*=\bigl((G^*/E(F))-E_0\bigr)^*
 \cong (G-E(F))/E_0.
\]
Thus $G$ would contain a minor $H^*\in\mathcal F'$, a contradiction.

Because $G$ is bridgeless, $G^*$ is loopless, and it is a block by \cite[Theorem~10.14]{BondyMurty2008}.
Suppose first that $G^*$ cannot be obtained by an extrusion. As $G^*$ has no $C_4(2,2,2,2)$ minor, it has no separating pair according to Rybnikov and Zaslavsky \cite[Theorem~6.18]{RybnikovZaslavsky2006}. Its underlying simple graph is therefore $3$-connected if it has at least four vertices. Every $3$-connected graph on at least five vertices has a $W_4$ minor \cite[p.~21]{RybnikovZaslavsky2006}. Accordingly, the underlying simple graph is $K_2$, $K_3$, or $K_4$. A dipole corresponds to a cycle of length at least two because $G$ is loopless. In the $K_3$ case, each edge has multiplicity at least two, as contracting an edge of multiplicity one would reverse an extrusion. Excluding $C_3(3,3,2)$ leaves $C_3(k,2,2)$ with $k\ge2$, whose dual is $\Theta_{2,2,k}$.

In the remaining $K_4$ case, let $m_{ij}$ be the multiplicity of $v_iv_j$ in $G^*$. If $\{v_iv_j:1\le i<j\le4,\ m_{ij}\ge2\}$ is a matching in the underlying $K_4$, it is contained in a pair of opposite edges, say $v_1v_2$ and $v_3v_4$. The corresponding edges in the dual $K_4$ are opposite, and replacing them by paths of lengths $m_{12}$ and $m_{34}$, respectively, gives $G$. Otherwise, label the vertices so that $m_{12}\ge m_{13}\ge m_{14}$ and $m_{13}\ge2$. For $\{i,j\}=\{2,3\}$, contracting an edge between $v_j$ and $v_4$ gives a triangle with multiplicities
\[
 m_{1i}\ge2,\qquad m_{1j}+m_{14}\ge3,\qquad m_{23}+m_{i4}\ge2.
\]
Since $C_3(3,3,2)$ is excluded, $m_{1i}=m_{23}+m_{i4}=2$ for $i=2,3$. Thus $m_{23}=m_{24}=m_{34}=1$ and $m_{14}\le m_{13}=2$. Because the three edges incident with $v_1$ in the underlying $K_4$ are dual to a triangle, we obtain $G\cong W(2,2,m_{14})$.

Suppose now that $G^*$ is obtained by an extrusion. Let $w_1$ be the new vertex, joined to $w_2$ by the new edge $e^*$ and to $w\ne w_2$ by $s\ge1$ edges. Write $e=uv$ for the edge dual to $e^*$.
Because $G^*$ is a block, the bond $\delta_{G^*}(\{w_1\})$ is dual to a cycle $P+e$ \cite[Theorem~10.16(b)]{BondyMurty2008}, where $P$ is the $u,v$-path formed by the edges dual to the $w_1w$-edges.
Deleting the leaf $w_1$ from the connected graph $G^*-w$ leaves $G^*-\{w_1,w\}$ connected. Hence $P$ is either a single edge or, by the observation on parallel edges, a path whose internal vertices have degree two in $G$. Moreover, from \eqref{eq:shores} we have $\Lambda(G-e)\subseteq\Lambda(G)$. For the reverse inclusion, it suffices to consider $X\in\Lambda(G)$ with $e\notin\delta_G(X)$, since otherwise deleting $e$ changes neither $G[X]$ nor $G[X^c]$.
In that case, the cycle $C=\delta_G(X)^*$ cannot contain both ends of $e^*$, because every cycle of $G^*-e^*$ through $w_1$ is a digon on $w_1,w$.
Therefore, $C$ remains a cycle in $G^*/e^*\cong(G-e)^*$. Bond--cycle duality then implies $\delta_{G-e}(X)=\delta_G(X)\in\Bonds(G-e)$, so $X\in\Lambda(G-e)$.
\end{proof}

\subsection{Proof of \texorpdfstring{\cref{thm:binary-torsion-classification}}{Theorem B}}

We first bound the invariant factors for the graphs obtained from $K_4$ in \cref{lem:dual-blocks}\textup{(i)}.

\begin{lemma}\label{lem:path-differences}
Let $G$ be obtained from $K_4$ by replacing two opposite edges by paths of positive lengths. Then all invariant factors of every row submatrix of $M_G$ belong to $\{1,2\}$.
\end{lemma}

\begin{proof}
Denote the two paths by $P_1$ and $P_2$, with $P_i$ oriented from $u_i$ to $v_i$. For $x\in\Z^{V(G)\setminus\{v_0\}}$, set $x(v_0)=0$ and define $\varphi(x)\in\Z^{|V(G)|-1}$ by
\[
 \varphi(x)=\bigl((x(u)-x(v))_{uv\in E(P_1)\cup E(P_2)},\,x(u_1)+x(v_1)-x(u_2)-x(v_2)\bigr).
\]
If $\varphi(x)=0$, then $x$ is constant on each path, and the last coordinate forces the two constants to agree. Since $x(v_0)=0$, we have $x=0$, showing that $\varphi$ is injective.

Next, for $B\in\Bonds(G)$, let $x$ be the column of $M_G^\top$ indexed by $B$. In view of \eqref{eq:shore-matrix}, the vector $x$ changes along each path precisely at the edges in $B$.
If $B$ meets both paths, it meets each in exactly one edge, as deleting any two edges of the same path disconnects $G$ and $B$ is minimal. Accordingly, $x(u_i)+x(v_i)=1$ for $i=1,2$, and $\|\varphi(x)\|_1=|B\cap E(P_1)|+|B\cap E(P_2)|=2$.
Otherwise, one path lies entirely in one shore of $B$, so the other shore $X$ is contained in the remaining path $P_i$. Because $G[X]$ is connected, it is a subpath of $P_i$. Whether or not $v_0\in X$, we have $|x(u_1)+x(v_1)-x(u_2)-x(v_2)|=|X\cap\{u_i,v_i\}|$. Summing the degrees in $P_i$ over $X$ therefore yields
\[
 \|\varphi(x)\|_1=|B\cap E(P_i)|+|X\cap\{u_i,v_i\}|=2|X|-2|E(G[X])|=2.
\]

Now fix $\mathcal S\subseteq\Bonds(G)$ and set $L=M_G[\mathcal S]^\top\Z^{\mathcal S}$. Because $\varphi(L)$ is generated by vectors of $\ell_1$-norm $2$, the images $g_i$ of the standard basis vectors in $\Z^{|V(G)|-1}/\varphi(L)$ have defining relations of the form $g_i=\pm g_j$, possibly with $i=j$.
Whenever $i\ne j$, eliminating $g_i$ by substitution preserves this form. After all such eliminations, the only nontrivial relations remaining are of the form $2g_i=0$. Hence $\Z^{|V(G)|-1}/\varphi(L)\cong\Z^s\oplus\Z_2^t$ for some integers $s,t\ge0$.
Moreover, the injectivity of $\varphi$ implies $\varphi^{-1}(\varphi(L))=L$, so the induced homomorphism $[x]\mapsto[\varphi(x)]$ is injective. Restricting it to the torsion subgroup and using the transpose of \eqref{eq:smith-normal-form}, we obtain
\[
 \bigoplus_{i=1}^{r_{\mathcal S}}\Z_{d_{\mathcal S,i}}
 \cong\operatorname{Tor}\bigl(\Z^{|V(G)|-1}/L\bigr)
 \hookrightarrow\operatorname{Tor}\bigl(\Z^{|V(G)|-1}/\varphi(L)\bigr)\cong\Z_2^t,
\]
where $\operatorname{Tor}$ denotes the torsion subgroup. Since $2$ annihilates the group on the right, we conclude that $d_{\mathcal S,i}\mid2$ for $1\le i\le r_{\mathcal S}$.
\end{proof}

\begin{proof}[Proof of \cref{thm:binary-torsion-classification}]
To prove \textup{(i)}$\Rightarrow$\textup{(ii)}, assume \textup{(i)} and proceed by induction on $|E(G)|$. If $G$ is outerplanar, \textup{(ii)} follows from \cref{thm:outerplanar-rigidity} and \eqref{eq:determinantal-divisor}.
If $G$ has more than one block, reducing each summand in \eqref{eq:block-rows} to Smith normal form yields diagonal entries in $\{1,2\}$ by induction, and since $1\mid2$, row and column permutations put the direct sum into Smith normal form. We may therefore assume that $G$ is a nonouterplanar block and hence bridgeless. If \cref{lem:dual-blocks}\textup{(ii)} holds, then for a common root, \eqref{eq:shore-matrix} implies $M_{G-e}=M_G$ up to row order, so induction applies.
Neither $W(2,2,1)$ nor $W(2,2,2)$ is possible: the former is isomorphic to $H_4$ from \eqref{eq:wheel-obstructions}, and contracting a rim edge of the latter yields $H_4$. Thus \cref{lem:dual-blocks}\textup{(i)} and \cref{lem:path-differences} leave only $G=\Theta_{2,2,k}$. In this remaining case, let $H$ be obtained from $G$ by joining the internal vertices of the first two paths. The new edge and the third path then correspond to opposite edges of $K_4$. From \eqref{eq:shores} we have $\Lambda(G)\subseteq\Lambda(H)$, so $M_G$ is a row submatrix of $M_H$ for a common root. \Cref{lem:path-differences} therefore establishes \textup{(ii)}.

Under \textup{(ii)}, \cref{lem:shore-completion} and \eqref{eq:determinantal-divisor} imply that for every nonsingular square submatrix $D$ of $M_G$,
\[
 |\det D|=|\det M_G[\mathcal S]|=\prod_{i=1}^{|V(G)|-1}d_{\mathcal S,i}
 \in\{2^j:j\in\Z_{\ge0}\}
\]
for some $\mathcal S\subseteq\Bonds(G)$ with $|\mathcal S|=|V(G)|-1$. This proves \textup{(iii)}. In turn, \textup{(iii)} implies that the determinant of every nonsingular square row submatrix $M_G[\mathcal S]$ is coprime to $|\Gamma|$ whenever $|\Gamma|$ is odd. Combining \eqref{eq:determinantal-divisor} with \eqref{eq:kernel-smith}, we obtain
\[
 n_G(\mathcal S;\Gamma)=\prod_{i=1}^{|V(G)|-1}|\Gamma[d_{\mathcal S,i}]|=1.
\]
Applying \cref{prop:square-comparison} then establishes \textup{(iv)}. Taking $\Gamma=\Z_9$ and $\Gamma'=\Z_3^2$ gives \textup{(v)}. Finally, if $G$ has a minor in $\mathcal F$, then \eqref{eq:obstruction-kernel} with $p=3$ produces an assigning $\alpha$ of $G$ such that
\[
 \widetilde m_G(\alpha;\Z_9)=2<8=\widetilde m_G(\alpha;\Z_3^2),
\]
which contradicts \textup{(v)}.
\end{proof}

\subsection[Prime-power orders and 2-torsion]{Prime-power orders and $2$-torsion}

The following corollary extends \cref{thm:outerplanar-rigidity}\textup{(iv)} and \cref{thm:binary-torsion-classification}\textup{(v)} to abelian groups of order $p^a$ for $p=2$ and $p=3$, respectively. In each case, a single inclusion between the supports of the multiplicity functions suffices.

\begin{corollary}\label{cor:two-three}
Let $G$ be a connected graph and $\Gamma$ an abelian group of order $p^a$ with $p\in\{2,3\}$, $a\ge2$, and $\Gamma\not\cong\Z_p^a$. Then
\[
\Supp(G,\Gamma)\subseteq\Supp(G,\Z_p^a)\iff \Gamma\equiv_G\Z_p^a\iff
  \begin{cases}
   G\text{ is outerplanar},&p=2,\\
   G\text{ has no minor in }\mathcal F,&p=3.
  \end{cases}
\]
\end{corollary}

\begin{proof}
The first equivalence follows from \cref{thm:support-rigidity}.
For the second, \cref{thm:outerplanar-rigidity}\textup{(iii)} and \cref{thm:binary-torsion-classification}\textup{(iv)} establish sufficiency for $p=2$ and $p=3$, respectively.
Conversely, suppose $G$ has a minor in $\{K_4,K_{2,3}\}$ for $p=2$ or in $\mathcal F$ for $p=3$.
Evaluating \eqref{eq:obstruction-kernel} yields an assigning $\alpha$ of $G$ satisfying
\[
 \widetilde m_G(\alpha;\Gamma)=|\Gamma[p]|-1<p^a-1=\widetilde m_G(\alpha;\Z_p^a),
\]
where the strict inequality holds because $\Gamma\not\cong\Z_p^a$. Hence $\Gamma\not\equiv_G\Z_p^a$.
\end{proof}

We conclude this section by extending \cref{thm:binary-torsion-classification}\textup{(iv)} from odd orders to arbitrary orders. For graphs with no minor in $\mathcal F$, the group order $|\Gamma|$ and the size of the $2$-torsion subgroup $\Gamma[2]$ determine all assigning multiplicities.

\begin{corollary}\label{cor:binary-torsion-comparison}
Let $G$ be a connected nonouterplanar graph with no minor in $\mathcal F$.
For any two finite abelian groups $\Gamma$ and $\Gamma'$ of the same order, we have
\[
 \Gamma\equiv_G \Gamma' \iff |\Gamma[2]|=|\Gamma'[2]|.
\]
\end{corollary}
\begin{proof}
Because $G$ has a $K_4$ or $K_{2,3}$ minor, necessity follows from \eqref{eq:obstruction-kernel} with $p=2$. Sufficiency is immediate from \cref{thm:binary-torsion-classification}\textup{(ii)} and \cref{thm:factor-comparison}.
\end{proof}

\section{Group connectivity}\label{sec:connectivity}
\Cref{cor:binary-torsion-comparison} shows that assigning multiplicities can distinguish finite abelian groups of the same order even on graphs with no minor in $\mathcal F$.
In contrast, \cref{thm:group-connectivity}\textup{(i)} shows that $\Gamma$-connectivity implies $\Gamma'$-connectivity whenever $|\Gamma|\le|\Gamma'|$, even on the larger class of graphs with no minor in $\mathcal F'$. Recall that for $|\Gamma|\ge3$, Lai \cite[Corollary~2.3(ii)]{Lai2003} showed that $G$ is $\Gamma$-connected if and only if contracting its maximal $\Gamma$-connected subgraphs yields $K_1$. On graphs with no minor in $\mathcal F'$, we show that it suffices to contract subgraphs $H$ satisfying
\[
 H\cong C_m\quad(2\le m<|\Gamma|)
 \qquad\text{or}\qquad
 H\cong K_{3,3}-e\quad(|\Gamma|=4).
\]
We call each such contraction a \emph{reduction}. In the two cases, $H$ is $\Gamma$-connected via \cite[Lemma~3.3]{Lai2000} and \cite[Theorem~2.6(iii), (iv)]{YanEtAl2010}, respectively. According to \cite[Proposition~2.1(i), (ii)]{Lai2003}, every contraction of a $\Gamma$-connected graph is $\Gamma$-connected, and the converse holds for each reduction.

For each positive integer $q$, we track the effect of reductions via
\begin{equation}\label{eq:excess}
 \Delta_q(G)\coloneqq(q-2)|E(G)|-(q-1)(|V(G)|-1).
\end{equation}
Contracting a connected subgraph $H$ of $G$ removes $|V(H)|-1$ vertices and all edges of $G[V(H)]$, so we obtain
\begin{equation}\label{eq:reduction}
 \Delta_q(G)-\Delta_q(G/E(H))=\Delta_q(H)+(q-2)|E(G[V(H)])\setminus E(H)|.
\end{equation}

\begin{lemma}\label{lem:large-girth}
Suppose $|\Gamma|\ge3$ and $G\ne K_1$ has no minor in $\mathcal F'$. If $G$ admits no reduction, then $G$ is not $\Gamma$-connected and $\Delta_{|\Gamma|}(G)\le0$, with strict inequality for $|\Gamma|\ge5$.
\end{lemma}

\begin{proof}
We induct on $|E(G)|$. For $G=K_2$, there is no nowhere-zero $\Gamma$-flow and $\Delta_{|\Gamma|}(G)=-1$.
If $G$ has a cut vertex $v$, write $G=H_1\cup H_2$, where $V(H_1)\cap V(H_2)=\{v\}$ and each $H_i$ is connected, contains an edge, and admits no reduction.
Because $H_2$ is induced and $G/E(H_2)\cong H_1$, identity \eqref{eq:reduction} implies
\[
 \Delta_{|\Gamma|}(G)=\Delta_{|\Gamma|}(H_1)+\Delta_{|\Gamma|}(H_2).
\]
Both assertions follow by induction, as contraction preserves $\Gamma$-connectivity.

We may therefore assume that $G$ is a bridgeless block. Suppose first that $G$ contains a path $P$ of length $|\Gamma|-1$ whose internal vertices have degree two in $G$.
Let $G'$ be obtained by deleting the internal vertices of $P$. Because every component of $G'$ contains an end of $P$, the graph $G'$ must be connected, for otherwise every edge of $P$ would be a bridge of $G$.
Applying \cite[Lemmas~9 and~11]{LuoXuYu2012} for $|\Gamma|=3$ and $|\Gamma|\ge4$, respectively, we see that
\[
 G\text{ is $\Gamma$-connected}\iff G'\text{ is $\Gamma$-connected}.
\]
Deleting the $|\Gamma|-2$ internal vertices removes precisely the $|\Gamma|-1$ edges of $P$, so \eqref{eq:excess} implies $\Delta_{|\Gamma|}(G)=\Delta_{|\Gamma|}(G')$. Both assertions now follow by induction, as $G'$ contains both ends of $P$ and admits no reduction.

Suppose now that no such path exists. Since any longer path with the same degree condition contains one of length $|\Gamma|-1$ and $G$ admits no reduction,
\[
 |E(P)|+2\le|\Gamma|\le|E(C)|
\]
for every path $P$ whose internal vertices have degree two in $G$ and every cycle $C$ of $G$. This rules out any cycle $C=P+e$ with $P$ as above. In particular, $G$ is not a cycle (take $P=G-e$ for any edge $e$), and \cref{lem:dual-blocks}\textup{(ii)} cannot hold. Each remaining graph in \cref{lem:dual-blocks}\textup{(i)} contains a $4$-cycle. Take $P$ to be any of the three paths forming $\Theta_{2,2,k}$, any rim arc of $W(2,2,\ell)$, or either of the two paths replacing opposite edges of $K_4$. In each case, two further edges complete $P$ to a cycle, so
\[
 |E(P)|+2=|\Gamma|\le4.
\]
In each of the first two families, one of the three paths has length two, forcing $|\Gamma|=4$ and hence all three paths to have length two. In the last family, $|\Gamma|=4$ would give $K_{3,3}-e$, contrary to the absence of a reduction. Therefore, up to isomorphism,
\[
 (|\Gamma|,G)\in\{(3,K_4),(4,K_{2,3}),(4,W(2,2,2))\},
\]
and in all three cases $\Delta_{|\Gamma|}(G)=0$ from \eqref{eq:excess}.

It remains to verify that $G$ is not $\Gamma$-connected in each of these three cases. When $|\Gamma|=3$, identify $\Gamma$ with $\Z_3$. In a nowhere-zero $\Z_3$-flow on $K_4$, the three signed contributions at each vertex must coincide in view of \eqref{eq:boundary}. Since the contributions of each edge at its ends are opposite, these common values would define a proper $2$-coloring of $K_4$, a contradiction. Now suppose $|\Gamma|=4$. Choose an element $\gamma\in\Gamma$ of order two and a vertex $v$ of degree three, taking the hub when $G=W(2,2,2)$. Set $b(v)=0$ and $b(u)=\gamma$ for $u\ne v$. As $|V(G)|$ is odd, $b\in Z(G,\Gamma)$. Suppose to the contrary that $f$ is a nowhere-zero $(\Gamma,b)$-flow, and write $\bar f$ for its image in $\Gamma/\langle\gamma\rangle\cong\Z_2$. Each edge $e$ of $G-v$ has an end $u$ of degree two in $G$. If $f(e)=\gamma$, then $b(u)=\gamma=-\gamma$ would force the other edge at $u$ to have value zero. Thus $\bar f(e)=1$ for every $e\in E(G-v)$. Because $\partial\bar f=0$, applying \eqref{eq:boundary} at the three neighbors $u\in N_G(v)$ and at $v$ yields
\[
 \bar f(uv)=\deg_{G-v}(u)\bmod 2\quad(u\in N_G(v)),\qquad
 \sum_{u\in N_G(v)}\bar f(uv)=0.
\]
The three neighbors of $v$ have the same degree in $G-v$, so all three values $\bar f(uv)$ vanish. As $f$ is nowhere zero, $f(uv)=\gamma$ for every $u\in N_G(v)$, contradicting
\[
 0=b(v)=(\partial f)(v)=3\gamma=\gamma\ne0.\qedhere
\]
\end{proof}

Suppose $G$ has no minor in $\mathcal F'$ and $|\Gamma|\ge3$. Each reduction decreases the number of vertices and preserves $\Gamma$-connectivity in both directions.
Since every minor of $G$ also avoids $\mathcal F'$, \cref{lem:large-girth} implies
\begin{equation}\label{eq:reduction-test}
 G\text{ is $\Gamma$-connected}\iff G\text{ reduces to }K_1.
\end{equation}
Next, from \eqref{eq:excess} we have $\Delta_{|\Gamma|}(C_m)=|\Gamma|-1-m$ and $\Delta_4(K_{3,3}-e)=1$. For every reduction contracting $H$, identity \eqref{eq:reduction} then shows that
\[
 \Delta_{|\Gamma|}(G)-\Delta_{|\Gamma|}(G/E(H))\ge\Delta_{|\Gamma|}(H)\ge0,
\]
with equality throughout if and only if $H$ is an induced $(|\Gamma|-1)$-cycle.
If $G$ is $\Gamma$-connected, we sum over any sequence of reductions from $G$ to $K_1$ to derive
\begin{equation}\label{eq:reduction-bound}
 \Delta_{|\Gamma|}(G)\ge\Delta_{|\Gamma|}(K_1)=0,
\end{equation}
with equality if and only if every step contracts an induced $(|\Gamma|-1)$-cycle in the current graph.

Finally, to translate \eqref{eq:reduction-bound} into the strength criterion, note that for any connected graph $G$ and $|\Gamma|\ge3$, identity \eqref{eq:excess} implies
\[
 \frac{|E_G(\mathcal P)|}{|\mathcal P|-1}
 -\frac{|\Gamma|-1}{|\Gamma|-2}
 =\frac{\Delta_{|\Gamma|}(G/\mathcal P)}{(|\Gamma|-2)(|\mathcal P|-1)}
\]
for every partition $\mathcal P$ of $V(G)$ into at least two parts. Splitting a disconnected part into its components strictly decreases the ratio in \eqref{eq:strength} without changing $E_G(\mathcal P)$. Thus the strength and cycle conditions in \cref{thm:group-connectivity}\textup{(ii)} are equivalent to the following requirement: for every partition $\mathcal P$ of $V(G)$ into at least two parts, each inducing a connected subgraph,
\begin{equation}\label{eq:excess-strength}
 \Delta_{|\Gamma|}(G/\mathcal P)\ge0,
 \quad\text{with strict inequality if $G/\mathcal P$ contains no $C_{|\Gamma|-1}$.}
\end{equation}

\begin{proof}[Proof of \cref{thm:group-connectivity}]
Suppose $G$ has no minor in $\mathcal F'$. All three assertions hold for $K_1$, since $\eta(K_1)=\infty$ and the empty flow realizes its only boundary. Assume therefore that $|V(G)|\ge2$. We begin with necessity in \textup{(ii)} and with \textup{(iii)}: suppose $|\Gamma|\ge3$ and $G$ is $\Gamma$-connected. Let $\mathcal P$ be any partition attaining $\eta(G)$. Because each part induces a connected subgraph, $G/\mathcal P$ is a contraction of $G$ and hence is $\Gamma$-connected. From \eqref{eq:reduction-bound} we obtain $\Delta_{|\Gamma|}(G/\mathcal P)\ge0$, so $\eta(G)\ge(|\Gamma|-1)/(|\Gamma|-2)$.
In case of equality, $\Delta_{|\Gamma|}(G/\mathcal P)=0$. Applying \eqref{eq:reduction-test} and \eqref{eq:reduction-bound}, we see that $G/\mathcal P$ reduces to $K_1$ by contracting induced $(|\Gamma|-1)$-cycles.
The first such cycle lies in $G/\mathcal P$, as required in \textup{(ii)}, while the last spans the graph immediately preceding $K_1$. Since this cycle is induced and each contraction merges parts of the current partition, $G/\mathcal P'\cong C_{|\Gamma|-1}$ for some coarsening $\mathcal P'$ of $\mathcal P$.
Conversely, any quotient $G/\mathcal P'\cong C_{|\Gamma|-1}$ ensures $\eta(G)\le(|\Gamma|-1)/(|\Gamma|-2)$ via \eqref{eq:strength}, proving \textup{(iii)}. Conversely, for sufficiency in \textup{(ii)}, suppose $|\Gamma|\ge3$ and $G$ is not $\Gamma$-connected. In view of \eqref{eq:reduction-test}, a maximal sequence of reductions ends at a quotient $G/\mathcal P\ne K_1$ with each part inducing a connected subgraph of $G$. As $G/\mathcal P$ admits no reduction, it contains no $C_{|\Gamma|-1}$. Thus \eqref{eq:excess-strength} would require $\Delta_{|\Gamma|}(G/\mathcal P)>0$, whereas \cref{lem:large-girth} forces $\Delta_{|\Gamma|}(G/\mathcal P)\le0$, with strict inequality for $|\Gamma|\ge5$.

Turning to \textup{(i)}, suppose $G$ is $\Gamma$-connected and $|\Gamma|\le|\Gamma'|$.
Because every boundary is realized by a nowhere-zero edge function, \eqref{eq:boundary-extension} implies
\[
 (|\Gamma|-1)^{|E(G)|}\ge |Z(G,\Gamma)|=|\Gamma|^{|V(G)|-1}.
\]
Accordingly, $|\Gamma|\ge3$. If $|\Gamma|=|\Gamma'|$, the conditions in \textup{(ii)} coincide. Otherwise, \textup{(ii)} yields
\[
 \eta(G)\ge\frac{|\Gamma|-1}{|\Gamma|-2}>\frac{|\Gamma'|-1}{|\Gamma'|-2}.
\]
In either case, $G$ is $\Gamma'$-connected by \textup{(ii)}.

Since every connected minor of $G$ also has no minor in $\mathcal F'$, \textup{(ii)} applies to each such minor, in particular for $\Z_3$, $\Z_4$, and $\Z_5$. For the converse, it suffices to show that each graph in $\mathcal F'$ violates the criterion in \textup{(ii)} for one of the three cyclic groups. Identity \eqref{eq:excess} gives $\Delta_3(W_4)=\Delta_5(\Theta_{2,3,3})=0$. Because $W_4$ contains no $C_2$ and $\Theta_{2,3,3}$ contains no $C_4$, the partition into singletons violates \eqref{eq:excess-strength} in both cases. On the other hand, $W_4$ is $\Z_3$-connected according to \cite[Proposition~3.6]{Lai2000}, and we now verify that $\Theta_{2,3,3}$ is $\Z_5$-connected. Orient its paths $P_1,P_2,P_3$ of lengths $2,3,3$, respectively, from $u$ to $v$. For $b\in Z(\Theta_{2,3,3},\Z_5)$, fix a $(\Z_5,b)$-flow $f$ and put
\[
 A_i=\Z_5\setminus f(E(P_i)),\qquad\text{so that}\quad |A_i|\ge5-|E(P_i)|\qquad(1\le i\le3).
\]
Because every nonzero element generates $\Z_5$, distinct elements of $A_3$ produce distinct translates of the nonempty proper subset $A_2$. Therefore,
\[
 |A_2+A_3|\ge |A_2|+1\ge3,\qquad |A_1|+|A_2+A_3|\ge6>5.
\]
It follows that $A_1\cap(-A_2-A_3)\ne\emptyset$, so we may choose $\gamma_i\in A_i$ with $\gamma_1+\gamma_2+\gamma_3=0$. For $e\in E(P_i)$, put $f'(e)=f(e)-\gamma_i\ne0$. The shifts cancel at every internal vertex, and \eqref{eq:boundary} shows that
\[
 (\partial f'-\partial f)(u)=-(\partial f'-\partial f)(v)=-\sum_{i=1}^3\gamma_i=0.
\]
Hence $\partial f'=b$.

Finally, let $G=K_{2,4}$. For any partition $\mathcal P$ as in \eqref{eq:excess-strength}, each $G[X]$ with $X\in\mathcal P$ is a tree, $C_4$, or $K_{2,3}$. From \eqref{eq:excess} we obtain $\Delta_4(G[X])\le0$ and $\Delta_4(G)=1$. Applying \eqref{eq:reduction} successively to the parts of $\mathcal P$ we derive
\[
 \Delta_4(G/\mathcal P)
 =\Delta_4(G)-\sum_{X\in\mathcal P}\Delta_4(G[X])
 \ge1.
\]
Thus $G$ satisfies \eqref{eq:excess-strength} but is not $\Z_4$-connected in view of \cite[Lemma~12]{LuoXuYu2012}.
\end{proof}

The order bound in \cref{thm:group-connectivity}\textup{(i)} is sharp for every $q\ge3$. Indeed, $C_{q-1}$ has no minor in $\mathcal F'$ and is $\Gamma'$-connected if and only if $|\Gamma'|\ge q$ \cite[Lemma~3.3]{Lai2000}. Moreover, for $|\Gamma|=4$, we derive from \eqref{eq:excess} and \eqref{eq:reduction-bound} that $2|E(G)|\ge3(|V(G)|-1)$ for every $\Gamma$-connected graph $G$ with no minor in $\mathcal F'$. Zhang and Yin \cite[Theorem~1.3]{ZhangYin2026} proved the same bound for simple $\Z_2^2$-connected graphs on three to ten vertices.

We next relate \cref{thm:group-connectivity} to collapsibility. A graph $G$ is \emph{collapsible} if, for every $X\subseteq V(G)$ of even cardinality, $G$ has a connected spanning subgraph whose odd-degree vertices are precisely those in $X$. Lai \cite[Theorem~1.5]{Lai1999} proved that every collapsible graph is $\Gamma$-connected for every abelian group $\Gamma$ of order four. Lai, Li, Shao, and Zhan \cite[Conjecture~7.5]{LaiEtAl2011} conjectured that this holds for every finite abelian group of order at least four. Han and Miao \cite[Theorems~3.3 and~4.9]{HanMiao2020} proved the conjecture for even orders at least four and odd orders at least $53$. The following corollary establishes both the conjecture and the converse of \cite[Theorem~1.5]{Lai1999} for graphs with no minor in $\mathcal F'$.

\begin{corollary}\label{cor:four-collapse}
For a connected graph $G$ with no minor in $\mathcal F'$, the following
are equivalent:
\begin{enumerate}[label=\textup{(\roman*)}]
\item $G$ is collapsible.
\item $G$ is $\Z_4$-connected.
\item $G$ is $\Z_2^2$-connected.
\item $G$ is $\Gamma$-connected for every finite abelian group $\Gamma$
of order at least four.
\item $G$ reduces to $K_1$ by contracting digons, triangles, or copies of $K_{3,3}-e$.
\end{enumerate}
\end{corollary}

\begin{proof}
The implications $\mathrm{(i)}\Rightarrow\mathrm{(ii)}\Rightarrow\mathrm{(iv)}$ follow from \cite[Theorem~1.5]{Lai1999} and \cref{thm:group-connectivity}\textup{(i)}, respectively. Specializing \textup{(iv)} to $\Gamma=\Z_2^2$ yields \textup{(iii)}, which is equivalent to \textup{(v)} via \eqref{eq:reduction-test}. Because $C_2$, $C_3$, and $K_{3,3}-e$ are collapsible, each contraction in \textup{(v)} preserves collapsibility in both directions \cite[Theorem~2.6(i), (iii)]{YanEtAl2010}. As $K_1$ is collapsible, \textup{(v)} implies \textup{(i)}.
\end{proof}

To count nowhere-zero $(\Gamma,b)$-flows, we reverse the reductions in \eqref{eq:reduction-test}. Throughout, surviving edges retain their orientations under contraction, and reversing an edge while negating its value preserves both the boundary and the nowhere-zero condition. For $b\in Z(C_m,\Gamma)$, fix a $(\Gamma,b)$-flow $f$ on a consistently oriented cycle $C_m$. In view of \eqref{eq:boundary}, any two $(\Gamma,b)$-flows on $C_m$ differ by a constant. From \eqref{eq:kochol-count}, we obtain
\begin{equation}\label{eq:translation-count}
 F(C_m,\alpha_{C_m,b};|\Gamma|)
 =\bigl|\{\gamma\in\Gamma:-\gamma\notin f(E(C_m))\}\bigr|
 =|\Gamma|-\bigl|f(E(C_m))\bigr|.
\end{equation}
Next, for a reduction $G'=G/E(H)$ and $b\in Z(G,\Gamma)$, let $b'$ be the boundary on $G'$ formed from $b$ by replacing the values on $V(H)$ with their sum. It follows from \eqref{eq:boundary} that every $(\Gamma,b)$-flow on $G$ restricts to a $(\Gamma,b')$-flow on $G'$. Since $H$ is $\Gamma$-connected, Lai \cite[Lemma~2.1]{Lai1999} guarantees a nowhere-zero $(\Gamma,b)$-flow extending each nowhere-zero $(\Gamma,b')$-flow on $G'$. We give a lower bound on the number of such extensions.

\begin{lemma}\label{lem:reduction-extensions}
Suppose $|\Gamma|\ge3$ and a reduction $G'=G/E(H)$ sends $b\in Z(G,\Gamma)$ to $b'$. Each nowhere-zero $(\Gamma,b')$-flow $f'$ on $G'$ extends to at least
\[
 (|\Gamma|-1)^{|E(G[V(H)])\setminus E(H)|}\bigl(1+\Delta_{|\Gamma|}(H)\bigr)
\]
nowhere-zero $(\Gamma,b)$-flows on $G$.
\end{lemma}
\begin{proof}
Extend $f'$ to $g\colon E(G)\to\Gamma$ by assigning arbitrary nonzero values to the edges in $E(G[V(H)])\setminus E(H)$ and zero to the edges of $H$. Since $\partial_Gg=b$ outside $V(H)$,
\[
 \sum_{v\in V(H)}(b-\partial_Gg)(v)
 =\sum_{v\in V(G)}(b-\partial_Gg)(v)=0.
\]
Thus $b_H=(b-\partial_Gg)|_{V(H)}\in Z(H,\Gamma)$. Extending each $h\colon E(H)\to\Gamma\setminus\{0\}$ by zero outside $H$, we have
\[
 \partial_G(g+h)=b\iff\partial_Hh=b_H.
\]
Moreover, the $(|\Gamma|-1)^{|E(G[V(H)])\setminus E(H)|}$ choices of $g$ produce disjoint sets of extensions. In view of \eqref{eq:kochol-count}, it suffices to prove
\[
 F(H,\alpha_{H,b_H};|\Gamma|)\ge 1+\Delta_{|\Gamma|}(H).
\]
If $H=C_m$, then combining \eqref{eq:translation-count} with \eqref{eq:excess} yields
\[
 F(H,\alpha_{H,b_H};|\Gamma|)\ge|\Gamma|-m=1+\Delta_{|\Gamma|}(H).
\]

It remains to treat the case $|\Gamma|=4$ and $H=K_{3,3}-e$. Write $H$ as a directed cycle $C=v_1v_2v_3v_4v_1$ and two directed paths $v_i u_i v_{i+2}$ for $i=1,2$. From \eqref{eq:boundary}, the pairs of nonzero edge values satisfying the boundary equation at $u_i$ are precisely
\[
 (\gamma_i,\gamma_i+b_H(u_i)),\qquad \gamma_i\in\Gamma\setminus\{0,-b_H(u_i)\}.
\]
The remaining boundary $b_C$ on $C$ is given by
\[
 b_C(v_i)=b_H(v_i)-\gamma_i,\qquad b_C(v_{i+2})=b_H(v_{i+2})+\gamma_i+b_H(u_i)\quad(i=1,2).
\]
Thus $\sum_{v\in V(C)}b_C(v)=\sum_{v\in V(H)}b_H(v)=0$. For $1\le j\le4$, let $S_j$ be the set of possible values of $b_C(v_j)$. Each $S_j$ has at least two elements, and each element uniquely determines the edge values on the path containing $v_j$. If $0\in S_j$ for some $j$, choose the values on the path through $v_j$ so that $b_C(v_j)=0$. Equation \eqref{eq:boundary} implies that the two edges of $C$ at $v_j$ have equal values in every $(\Gamma,b_C)$-flow on $C$. Consequently, \eqref{eq:translation-count} ensures $F(C,\alpha_{C,b_C};4)\ge1$ for each choice on the other path. Since there are at least two such choices, $F(H,\alpha_{H,b_H};4)\ge2=1+\Delta_4(H)$.

Suppose now that $0\notin S_j$ for all $j$. In any $(\Gamma,b_C)$-flow $f$ on $C$, adjacent edges have distinct values, so each repeated value occurs on exactly one pair of opposite edges. From \eqref{eq:boundary} and \eqref{eq:translation-count}, we deduce
\[
 F(C,\alpha_{C,b_C};4)=4-|f(E(C))|=\bigl|\{i\in\{1,2\}:b_C(v_i)+b_C(v_{i+1})=0\}\bigr|.
\]
Because $v_i$ and $v_{i+1}$ lie on different paths for $i=1,2$, the relation $b_C(v_i)+b_C(v_{i+1})=0$ holds for exactly $|S_i\cap(-S_{i+1})|$ admissible pairs $(\gamma_1,\gamma_2)$. Each intersection is nonempty because both sets contain at least two of the three nonzero elements of $\Gamma$. Summing over all admissible pairs, we find
\[
 F(H,\alpha_{H,b_H};4)=|S_1\cap(-S_2)|+|S_2\cap(-S_3)|\ge2=1+\Delta_4(H).\qedhere
\]
\end{proof}

Iterating \cref{lem:reduction-extensions} along a reduction sequence bounds the number of nowhere-zero $(\Gamma,b)$-flows from below and counts the boundaries for which this flow is unique.

\begin{theorem}\label{thm:boundary-counts}
Let $\Gamma$ be a finite abelian group with $|\Gamma|\ge3$ and $G$ a $\Gamma$-connected graph with no minor in $\mathcal F'$.
\begin{enumerate}[label=\textup{(\roman*)}]
\item Write $\Delta_{|\Gamma|}(G)=a(|\Gamma|-2)+r$, where $a,r\in\Z$ and $0\le r<|\Gamma|-2$. Then for every $b\in Z(G,\Gamma)$ we have $F(G,\alpha_{G,b};|\Gamma|)\ge(|\Gamma|-1)^a(r+1)$.
\item The number of boundaries $b\in Z(G,\Gamma)$ admitting a unique nowhere-zero $(\Gamma,b)$-flow is
\[
 \sum_{\substack{\alpha:\,\widetilde m_G(\alpha;\Gamma)>0\\ F(G,\alpha;|\Gamma|)=1}}
 \widetilde m_G(\alpha;\Gamma)
 =
 \begin{cases}
  ((|\Gamma|-1)!)^{|E(G)|-|V(G)|+1},&\Delta_{|\Gamma|}(G)=0,\\
  0,&\Delta_{|\Gamma|}(G)>0.
 \end{cases}
\]
\end{enumerate}
\end{theorem}
\begin{proof}
Using \eqref{eq:reduction-test}, choose a sequence of reductions $G=G_0,\ldots,G_s=K_1$, where $G_i=G_{i-1}/E(H_i)$ for $1\le i\le s$.

\textup{(i)} Fix $b\in Z(G,\Gamma)$. For each $i$, take one copy of $\Delta_{|\Gamma|}(H_i)$ and $|E(G_{i-1}[V(H_i)])\setminus E(H_i)|$ copies of $|\Gamma|-2$. Denote the resulting sequence by $k_1,\ldots,k_n$. From \eqref{eq:excess} and \eqref{eq:reduction},
\[
 0\le k_j\le|\Gamma|-2,\qquad
 \sum_{j=1}^n k_j=\Delta_{|\Gamma|}(G)=a(|\Gamma|-2)+r.
\]
Because distinct flows on $G_i$ have disjoint sets of extensions to $G_{i-1}$, iterating \cref{lem:reduction-extensions} from the empty flow on $K_1$ and using \eqref{eq:kochol-count}, we obtain
\[
 F(G,\alpha_{G,b};|\Gamma|)
 \ge\prod_{j=1}^n(1+k_j)
 \ge(|\Gamma|-1)^a(r+1).
\]
For the last inequality, minimize the product over all integer $n$-tuples with the given bounds and sum. Replacing two entries $0<x\le y<|\Gamma|-2$ by $x-1,y+1$ decreases the product, as $(1+x)(1+y)-x(y+2)=1+y-x>0$. Thus at most one entry of a minimizing tuple lies strictly between $0$ and $|\Gamma|-2$, and the prescribed sum then forces $a$ entries to equal $|\Gamma|-2$, one to equal $r$ if $r>0$, and all others to vanish.

\textup{(ii)} In view of \eqref{eq:kochol-count} and \eqref{eq:assigning-multiplicity}, the stated sum counts the boundaries $b$ admitting a unique nowhere-zero $(\Gamma,b)$-flow. By \textup{(i)}, it remains to consider $\Delta_{|\Gamma|}(G)=0$. According to the equality case of \eqref{eq:reduction-bound}, each $H_i$ is an induced $(|\Gamma|-1)$-cycle in $G_{i-1}$, so $E(G_{i-1})\setminus E(G_i)=E(H_i)$. Hence $E(G)=\bigsqcup_{i=1}^s E(H_i)$, and we may orient each $H_i$ consistently. Now fix $f\colon E(G)\to\Gamma\setminus\{0\}$ and put $b=\partial_G f$. Since $f|_{E(G_{i-1})}$ realizes the boundary induced by $b$, an extension of $f|_{E(G_i)}$ to $G_{i-1}$ has this boundary if and only if it agrees with $f+\gamma$ on $E(H_i)$ for some $\gamma\in\Gamma$. By \eqref{eq:translation-count}, there are exactly $|\Gamma|-|f(E(H_i))|$ nowhere-zero extensions with this boundary. \cref{lem:reduction-extensions} ensures that any two of them lift to distinct nowhere-zero $(\Gamma,b)$-flows on $G$. Conversely, if each $f|_{E(G_i)}$ has a unique such extension, induction from $G_s=K_1$ forces every nowhere-zero $(\Gamma,b)$-flow on $G$ to equal $f$. Hence
\[
 F(G,\alpha_{G,b};|\Gamma|)=1
 \iff f(E(H_i))=\Gamma\setminus\{0\}
 \quad\text{for all }1\le i\le s.
\]
Because $|E(H_i)|=|\Gamma|-1$, the condition on the right holds precisely when each restriction $f|_{E(H_i)}$ is a bijection onto $\Gamma\setminus\{0\}$. Thus $f\mapsto\partial_G f$ defines a bijection between these edge functions and the boundaries counted in \textup{(ii)}. Because the sets $E(H_i)$ partition $E(G)$, the number of such boundaries is $\prod_{i=1}^s |E(H_i)|! =\bigl((|\Gamma|-1)!\bigr)^s$, where \eqref{eq:excess} implies
\[
 s=\frac{|E(G)|}{|\Gamma|-1}=|E(G)|-|V(G)|+1.\qedhere
\]
\end{proof}

\section{Wheels and comparison at a fixed group order}\label{sec:wheels}

\Cref{thm:boundary-counts}\textup{(ii)} counts the boundaries $b$ admitting a unique nowhere-zero $(\Gamma,b)$-flow by summing assigning multiplicities.
For $G=W(\ell_1,\ldots,\ell_s)$, write $m=\sum_{h=1}^s\ell_h$ and $\ell_{\max}=\max_{1\le h\le s}\ell_h$. For each integer $2\le d\le m-\ell_{\max}$, \cref{main:wheels}\textup{(ii)} constructs an assigning whose multiplicity counts the elements of order $d$ in $\Gamma$. We then determine which sets of prime-power indices suffice to test $\Gamma\equiv_G\Gamma'$ at a fixed group order.

To prove \cref{main:wheels}\textup{(i)}, note from \cref{thm:factor-comparison} that the problem reduces to determining which integers occur as invariant factors of row submatrices of $M_G$. In view of \eqref{eq:root-change}, we root $G$ at its hub $v_0$. For $G=W_m$, the shore equations over $\mathbb Q$ define the connected subgraph arrangement of $C_m$.
Cuntz and K\"uhne \cite[Proposition~3.1]{CuntzKuehne2025} gave a linear embedding of $(\mathbb Q^m)^*$ into $(\mathbb Q^{m+1})^*$ that maps the defining forms of this arrangement, up to sign, to those of the cone over the Shi arrangement.
Instead, we use a unimodular change of coordinates that also applies when spokes are deleted.
Specifically, after a cyclic relabeling, we may assume $\ell_1=\ell_{\max}$ and put
\begin{equation}\label{eq:rim-intervals}
 L_0=0,\qquad L_h=\ell_1+\cdots+\ell_h,\qquad
 \mathcal I_h=\{L_{h-1},\ldots,L_h-1\}\qquad(1\le h\le s).
\end{equation}
Label the rim vertices $v_1,\ldots,v_m$ cyclically so that the neighbor set of the hub is $N_G(v_0)=\{v_{L_1},\ldots,v_{L_s}\}$.
For $b\in Z(G,\Gamma)$, define the partial sums
\begin{equation}\label{eq:rim-coordinates}
 x_0=0,\qquad x_i=\sum_{j=1}^i b(v_j)\quad(1\le i\le m).
\end{equation}
Since $b(v_i)=x_i-x_{i-1}$ for $1\le i\le m$, this change of coordinates is unimodular over $\Z$. In particular, it is invertible over every finite abelian group.

We next express the shore equations in these coordinates. For $0\le i<j<m$, set $X_{ij}=\{v_{i+1},\ldots,v_j\}$ and $\overline X_{ij}=V(C_m)\setminus X_{ij}$. The whole rim is a shore. According to \eqref{eq:shores}, every other shore avoiding $v_0$ is a proper cyclic interval of the form $X_{ij}$ if it omits $v_m$ and $\overline X_{ij}$ otherwise. Because $v_m=v_{L_s}\in\overline X_{ij}\cap N_G(v_0)$, every $X_{ij}$ is a shore, whereas
\[
 \begin{aligned}
  \overline X_{ij}\text{ is a shore}
  &\iff X_{ij}\cap N_G(v_0)\ne\emptyset\\
  &\iff i<L_h\le j\text{ for some }1\le h<s\\
  &\iff i\text{ and }j\text{ lie in different intervals }\mathcal I_h.
\end{aligned}
\]
From \eqref{eq:rim-coordinates}, we have
\[
 \sum_{v\in X_{ij}}b(v)=x_j-x_i,\qquad
 \sum_{v\in\overline X_{ij}}b(v)=x_m-x_j+x_i.
\]
Under \eqref{eq:shore-matrix}, the whole rim corresponds to $x_m=0$, and the remaining shore equations take the form
\begin{equation}\label{eq:rim-differences}
 x_j-x_i=\varepsilon x_m\quad(0\le i<j<m),\qquad
 \varepsilon\in
 \begin{cases}
  \{0\},&i,j\text{ in the same }\mathcal I_h,\\
  \{0,1\},&i,j\text{ in different intervals}.
 \end{cases}
\end{equation}
To analyze the resulting row submatrices, we encode each equation in \eqref{eq:rim-differences} as a directed edge $e:i\to j$ of weight $\varepsilon_e=\varepsilon$ on $\{0,\ldots,m-1\}$. For a traversal of a path or cycle $P$, denote by $P^+$ and $P^-$ the sets of forward and backward edges, traversed with and against their orientations, respectively. Set
\[
 t(P)=\sum_{e\in P^+}\varepsilon_e-\sum_{e\in P^-}\varepsilon_e.
\]

\begin{lemma}\label{lem:wheel-smith}
Let $G=W(\ell_1,\ldots,\ell_s)$. For every nonempty $\mathcal S\subseteq\Bonds(G)$, the invariant factors of $M_G[\mathcal S]$ satisfy
\[
 d_{\mathcal S,i}=1\quad(1\le i<r_{\mathcal S}),\qquad
 1\le d_{\mathcal S,r_{\mathcal S}}\le m-\ell_{\max}.
\]
\end{lemma}
\begin{proof}
Apply \eqref{eq:rim-coordinates} to $M_G[\mathcal S]$ and negate the rows for $\overline X_{ij}$. From \eqref{eq:rim-differences}, each selected edge $e:i\to j$ contributes the row $x_j-x_i-\varepsilon_e x_m$.
Ignoring orientations, choose a spanning forest $F$ of the multigraph on $\{0,\ldots,m-1\}$ formed by the selected edges. Root each tree, taking $0$ as the root of its component. Denote by $P_i$ the path from the root $r_i$ to each nonroot vertex $i$, and traverse the fundamental cycle $C_e$ of each selected edge $e$ outside $F$ so that $t(C_e)\ge0$.

Replace the row of the parent edge of each nonroot vertex $i$ by the signed sum along $P_i$, and the row of each edge $e$ outside $F$ by the signed sum around $C_e$. Taken over the original edge rows, these sums telescope to
\[
 x_i-x_{r_i}-t(P_i)x_m,\qquad -t(C_e)x_m,
\]
respectively. With the forest edges first, ordered by nondecreasing depth of the child, the row transformation is lower triangular with diagonal entries $\pm1$. Placing the nonroot columns first in the order of the path rows and keeping $x_m$ last, we obtain
\[
 M_G[\mathcal S]\sim
 \begin{bmatrix}
 I_{|E(F)|}&*&*\\
 0&0&\mathbf c
 \end{bmatrix}
 \sim
 \begin{bmatrix}
 I_{|E(F)|}&0&0\\
 0&0&\mathbf c
 \end{bmatrix},
\]
where $\mathbf c$ consists of the entries $-t(C_e)$, together with $1$ if the whole rim is selected. The second equivalence uses column operations to clear the starred blocks.

In view of \eqref{eq:rim-differences}, the forward edges of weight $1$ on each $C_e$ have distinct heads outside $\mathcal I_1$. Hence
\[
 0\le t(C_e)\le\sum_{f\in C_e^+}\varepsilon_f
 \le m-|\mathcal I_1|=m-\ell_{\max}.
\]
If $\mathbf c$ is empty or zero, all invariant factors are $1$. Otherwise, the identity block contributes $|E(F)|$ unit invariant factors. As $m-\ell_{\max}\ge1$, formula \eqref{eq:determinantal-divisor} yields
\[
 1\le d_{\mathcal S,|E(F)|+1}=\gcd_j|c_j|\le m-\ell_{\max}.\qedhere
\]
\end{proof}

\begin{proof}[Proof of \cref{main:wheels}]
\textup{(i)} Combining \cref{thm:factor-comparison,lem:wheel-smith}, we see that it suffices to realize each integer $2\le d\le m-\ell_{\max}$ as an invariant factor of a row submatrix of $M_G$. Fix such an integer $d$. For $c=0,\ldots,\ell_{\max}-1$, list the indices $L_{h-1}+c$ with $1\le h\le s$ and $\ell_h>c$ in increasing order of $h$. Concatenating these lists produces a spanning path $F$ starting at $0$, and joining its last vertex to $0$ forms a cycle $C$. Because $\ell_1=\ell_{\max}$, each list begins with $c\in\mathcal I_1$ in view of \eqref{eq:rim-intervals}. Therefore, each of the $m-\ell_{\max}$ indices outside $\mathcal I_1$ is reached by a forward step from an earlier interval. Using \eqref{eq:rim-differences}, we may assign weight $1$ to any $d$ of these steps and weight $0$ to all other steps of $C$. Let $\mathcal S$ consist of the $m$ corresponding bonds, so that traversing $C$ along $F$ and back to $0$ yields $t(C)=d$, and denote by $P_i$ the path in $F$ from $0$ to $i$ for $1\le i<m$. As $C$ is the only fundamental cycle, the row transformation in the proof of \cref{lem:wheel-smith} produces
\[
 x_i-t(P_i)x_m\quad(1\le i<m),\qquad -dx_m.
\]
The last block is therefore $\mathbf c=(-d)$, and hence $M_G[\mathcal S]\sim I_{m-1}\oplus[d]$. It follows that
\begin{equation}\label{eq:wheel-smith-witness}
 d_{\mathcal S,m}=|\det M_G[\mathcal S]|=d.
\end{equation}
This proves \textup{(i)}.

\textup{(ii)} Keep $\mathcal S$ and $F$ as in \textup{(i)}. For any finite abelian group $\Gamma$ and $b\in Z(G,\Gamma)$, the transformed rows in \textup{(i)} and \eqref{eq:compatible-zero-set} imply
\[
 \mathcal S\subseteq\Bonds(G,b)
 \iff x_m\in\Gamma[d]\ \text{and}\ x_i=t(P_i)x_m\quad(1\le i<m).
\]
From \eqref{eq:boundary-extension} and \eqref{eq:rim-coordinates}, each $\gamma=x_m\in\Gamma[d]$ determines a unique boundary $b^{(\gamma)}$ whose values are fixed integer multiples of $\gamma$. Consequently, $\gamma\mapsto b^{(\gamma)}$ is the bijection in \cref{lem:exact-order}.
Now take $\Gamma=\Z_d$ and $\gamma=1$. For each prime $p\mid d$, let $i$ be the terminal vertex of the $(d/p)$th step of weight $1$ along $F$. Then the shore sum
\[
 \sum_{v\in X_{0i}}b^{(1)}(v)=t(P_i)=\frac{d}{p}
\]
has order $p$ in $\Z_d$. We therefore conclude from \cref{lem:exact-order} that \textup{(ii)} holds with $\alpha_d=\alpha_{G,b^{(1)}}$.
\end{proof}

For $G=W(\ell_1,\ldots,\ell_s)$, fix the assignings $\alpha_d$ from \cref{main:wheels}\textup{(ii)} for $2\le d\le m-\ell_{\max}$. For a prime power $d=p^j$ in this range, counting elements of order $p^j$ gives
\begin{equation}\label{eq:wheel-prime-power}
 \widetilde m_G(\alpha_{p^j};\Gamma)
 =|\Gamma[p^j]\setminus\Gamma[p^{j-1}]|
 =|\Gamma[p^j]|-|\Gamma[p^{j-1}]|.
\end{equation}
For each prime $p$, write $\Gamma_p\cong\bigoplus_i\Z_{p^{a_i}}$ with $a_i\ge1$, and set $c_j(\Gamma_p)=|\{i:a_i\ge j\}|$ for $j\ge1$. As $\Gamma[p^j]=\Gamma_p[p^j]$ for $j\ge0$, taking successive ratios in \eqref{eq:p-power-count} and grouping the cyclic summands by order yield, respectively,
\begin{equation}\label{eq:primary-columns}
 \frac{|\Gamma[p^j]|}{|\Gamma[p^{j-1}]|}
 =\prod_{i:a_i\ge j}p
 =p^{c_j(\Gamma_p)}\quad(j\ge1),\qquad
 \Gamma_p\cong\bigoplus_{j\ge1}\Z_{p^j}^{\,c_j(\Gamma_p)-c_{j+1}(\Gamma_p)}.
\end{equation}
\begin{corollary}\label{cor:wheel-recovery}
Let $\Gamma$ and $\Gamma'$ be finite abelian groups.
\begin{enumerate}[label=\textup{(\roman*)}]
\item If $G=W(\ell_1,\ldots,\ell_s)$ and $|\Gamma|=|\Gamma'|$, then
\[
 \Gamma\equiv_{G}\Gamma'
 \iff
 \widetilde m_G(\alpha_d;\Gamma)
 =\widetilde m_G(\alpha_d;\Gamma')
 \quad\text{for every prime power }2\le d\le m-\ell_{\max}.
\]
\item Taking $\alpha_d$ on $W_{d+1}$, we have
\[
 \Gamma\cong\Gamma'
 \iff
 \widetilde m_{W_{d+1}}(\alpha_d;\Gamma)
 =\widetilde m_{W_{d+1}}(\alpha_d;\Gamma')
 \quad\text{for every prime power }d\ge2.
\]
\end{enumerate}
\end{corollary}
\begin{proof}
The forward implications follow from the definition of $\equiv_G$ and \cref{main:wheels}\textup{(ii)}, respectively. Conversely, suppose the specified multiplicities agree. Fix a prime $p$ and an integer $j\ge1$, with $p^j\le m-\ell_{\max}$ in \textup{(i)}. For $1\le i\le j$, apply \eqref{eq:wheel-prime-power} to $G$ in \textup{(i)} and to $W_{p^i+1}$ in \textup{(ii)}. Summing the resulting equalities, we obtain
\[
 |\Gamma[p^j]|-|\Gamma'[p^j]|
 =|\Gamma[1]|-|\Gamma'[1]|=0.
\]
In \textup{(i)}, relation \eqref{eq:torsion-product} now implies $|\Gamma[d]|=|\Gamma'[d]|$ for $2\le d\le m-\ell_{\max}$, so $\Gamma\equiv_G\Gamma'$ in view of \cref{main:wheels}\textup{(i)}. In \textup{(ii)}, identity \eqref{eq:primary-columns} yields $c_j(\Gamma_p)=c_j(\Gamma'_p)$ for every prime $p$ and every $j\ge1$. Hence $\Gamma_p\cong\Gamma'_p$ for every $p$ and therefore $\Gamma\cong\Gamma'$.
\end{proof}

We now turn to comparing finite abelian groups of a fixed order $q$. For nonisomorphic abelian groups $\Gamma,\Gamma'$ of order $q$, the following minimum exists by \eqref{eq:primary-columns}:
\begin{equation}\label{eq:first-distinguishing-order}
 d_0\coloneqq\min\{d\ge2:|\Gamma[d]|\ne|\Gamma'[d]|\}.
\end{equation}

\begin{lemma}\label{lem:first-difference}
Let $q\ge2$ be an integer.
\begin{enumerate}[label=\textup{(\roman*)}]
\item For any two nonisomorphic abelian groups of order $q$, the integer $d_0$ in \eqref{eq:first-distinguishing-order} is a prime power and $d_0^2\mid q$.
\item For every prime power $p^j\ge2$ with $p^{2j}\mid q$, there exist abelian groups $\Gamma,\Gamma'$ of order~$q$ such~that
\[
 |\Gamma[k]|\ne|\Gamma'[k]|\iff \nu_p(k)=j\qquad(k\ge1).
\]
\end{enumerate}
\end{lemma}
\begin{proof}
\textup{(i)} The product formula \eqref{eq:torsion-product} yields $|\Gamma[p^j]|\ne|\Gamma'[p^j]|$ for some prime power $p^j\mid d_0$, so minimality in \eqref{eq:first-distinguishing-order} forces $d_0=p^j$. Interchanging $\Gamma$ and $\Gamma'$ if necessary, we have
\[
 |\Gamma'[p^j]|<|\Gamma[p^j]|\le|\Gamma_p|=|\Gamma'_p|,
\]
because $|\Gamma|=|\Gamma'|$. Consequently, $\Gamma'_p$ has a cyclic summand of order greater than $p^j$. As $|\Gamma[p^{j-1}]|=|\Gamma'[p^{j-1}]|$ by minimality, \eqref{eq:primary-columns} implies
\[
 1\le c_j(\Gamma'_p)<c_j(\Gamma_p),\qquad
 \nu_p(q)=\sum_i a_i\ge j\,c_j(\Gamma_p)\ge2j.
\]

\textup{(ii)} Take
\[
 \Gamma=\Z_{p^j}^2\oplus\Z_{q/p^{2j}},\qquad
 \Gamma'=\Z_{p^{j+1}}\oplus\Z_{p^{j-1}}\oplus\Z_{q/p^{2j}}.
\]
For $k\ge1$, we count in each cyclic summand as in \eqref{eq:p-power-count} and cancel the common factor $\gcd(k,q/p^{2j})$:
\[
 \frac{|\Gamma[k]|}{|\Gamma'[k]|}
 =\frac{\gcd(k,p^j)^2}{\gcd(k,p^{j-1})\gcd(k,p^{j+1})}
 =\begin{cases}p,&\nu_p(k)=j,\\1,&\nu_p(k)\ne j.\end{cases}\qedhere
\]
\end{proof}

From \cref{lem:first-difference}, the possible values of $d_0$ for pairs of nonisomorphic abelian groups of order $q$ are precisely the prime powers $p^j$ with $j\ge1$ and $p^{2j}\mid q$. This characterization leads to the following criterion for distinguishing all such pairs.

\begin{theorem}\label{thm:fixed-order}
Let $G$ be a connected graph and $q\ge2$ an integer. Then $G$ distinguishes every pair of nonisomorphic abelian groups of order $q$ if and only if, for every prime $p\mid q$,
\[
 \{1,\ldots,\lfloor\nu_p(q)/2\rfloor\}
 \subseteq
 \{\nu_p(d_{\mathcal S,i}):\mathcal S\subseteq\Bonds(G),\ 1\le i\le r_{\mathcal S}\}.
\]
\end{theorem}
\begin{proof}
Suppose $G$ distinguishes every such pair. For each prime $p$ and each $j\ge1$ with $p^{2j}\mid q$, apply \cref{thm:factor-comparison} to the pair in \cref{lem:first-difference}\textup{(ii)}. Some invariant factor $k$ of a row submatrix of $M_G$ must then satisfy $\nu_p(k)=j$.

Conversely, assume the stated inclusions and take nonisomorphic abelian groups $\Gamma,\Gamma'$ of order $q$. From \cref{lem:first-difference}\textup{(i)}, we have $d_0=p^j$ for some prime $p$ and integer $j\ge1$ with $p^{2j}\mid q$. By assumption, we may choose an invariant factor $k=d_{\mathcal S,i}$ with $\nu_p(k)=j$. Combining \eqref{eq:torsion-product} and \eqref{eq:first-distinguishing-order}, we obtain
\[
 p^{\nu_p(|\Gamma[k]|)}=|\Gamma[d_0]|\ne|\Gamma'[d_0]|=p^{\nu_p(|\Gamma'[k]|)}.
\]
Hence $\Gamma\not\equiv_G\Gamma'$ by \cref{thm:factor-comparison}.
\end{proof}

\begin{corollary}\label{cor:wheel-fixed-order}
Let $q\ge2$ be an integer. The graph $G=W(\ell_1,\ldots,\ell_s)$ distinguishes every pair of nonisomorphic abelian groups of order $q$ if and only if
\[
 m-\ell_{\max}\ge \max_{p\mid q}p^{\lfloor\nu_p(q)/2\rfloor}.
\]
\end{corollary}
\begin{proof}
Fix a prime $p\mid q$. For every integer $j\ge1$,
\[
 j\in\{\nu_p(d_{\mathcal S,i}):\mathcal S\subseteq\Bonds(G),\ 1\le i\le r_{\mathcal S}\}
 \iff p^j\le m-\ell_{\max}.
\]
The forward implication follows from $p^j\le d_{\mathcal S,i}\le m-\ell_{\max}$ via \cref{lem:wheel-smith}, and the converse from \eqref{eq:wheel-smith-witness} with $d=p^j$. Because $m-\ell_{\max}\ge1$, the inclusion in \cref{thm:fixed-order} is equivalent to $p^{\lfloor\nu_p(q)/2\rfloor}\le m-\ell_{\max}$.
\end{proof}

We now determine which of the multiplicities in \cref{cor:wheel-recovery}\textup{(i)} suffice when the group order is fixed. Fix $G=W(\ell_1,\ldots,\ell_s)$ and an integer $q\ge2$. For each prime $p\mid q$, set
\[
 h_p=\max\{j\in\Z_{\ge0}:p^{2j}\mid q,\ p^j\le m-\ell_{\max}\}.
\]

\begin{theorem}\label{thm:minimum-tests}
Let $\mathcal D$ be a set of prime powers in $[2,m-\ell_{\max}]$. For abelian groups $\Gamma$ of order $q$, the values $\widetilde m_G(\alpha_k;\Gamma)$ for $k\in\mathcal D$ determine all assigning multiplicities on $G$ if~and~only~if
\[
 \mathcal D\cap\{p^j,p^{j+1}\}\ne\emptyset
 \qquad(p\mid q,\ 1\le j\le h_p).
\]
The minimum size of such a set $\mathcal D$ is $\sum_{p\mid q}\lceil h_p/2\rceil$.
\end{theorem}
\begin{proof}
Let $\Gamma,\Gamma'$ be abelian groups of order $q$. For each prime power $2\le p^i\le m-\ell_{\max}$, combining \eqref{eq:wheel-prime-power} with \eqref{eq:primary-columns} yields
\[
 \gcd\bigl(p^{\nu_p(q)},\widetilde m_G(\alpha_{p^i};\Gamma)\bigr)=\gcd\bigl(p^{\nu_p(q)},|\Gamma[p^{i-1}]|(p^{c_i(\Gamma_p)}-1)\bigr)=|\Gamma[p^{i-1}]|.
\]
The last equality holds because $p\nmid p^{c_i(\Gamma_p)}-1$ if $c_i(\Gamma_p)>0$, whereas $\Gamma[p^{i-1}]=\Gamma_p$ otherwise. From this identity and \eqref{eq:wheel-prime-power}, we obtain
\begin{equation}\label{eq:adjacent-torsion}
 \widetilde m_G(\alpha_{p^i};\Gamma)=\widetilde m_G(\alpha_{p^i};\Gamma')
 \iff
 \begin{cases}
  |\Gamma[p^{i-1}]|=|\Gamma'[p^{i-1}]|,\\
  |\Gamma[p^i]|=|\Gamma'[p^i]|.
 \end{cases}
\end{equation}

Suppose $\Gamma\not\equiv_G\Gamma'$. Combining \cref{main:wheels}\textup{(i)} with \cref{lem:first-difference}\textup{(i)}, we find that the integer $d_0$ in \eqref{eq:first-distinguishing-order} satisfies $d_0=p^j$ for some $p\mid q$ and $1\le j\le h_p$. Because $|\Gamma[p^j]|\ne|\Gamma'[p^j]|$, we deduce from \eqref{eq:adjacent-torsion} that
\[
 \mathcal D\cap\{p^j,p^{j+1}\}
 \subseteq
 \{k\in\mathcal D:\widetilde m_G(\alpha_k;\Gamma)\ne\widetilde m_G(\alpha_k;\Gamma')\}.
\]
Thus the intersection condition is sufficient. Conversely, fix a prime $p\mid q$ and an integer $1\le j\le h_p$. As $p^{2j}\mid q$, choose $\Gamma,\Gamma'$ as in \cref{lem:first-difference}\textup{(ii)}. Because $p^j$ is the only prime power $k$ with $|\Gamma[k]|\ne|\Gamma'[k]|$, equivalence \eqref{eq:adjacent-torsion} shows that
\[
 \widetilde m_G(\alpha_k;\Gamma)\ne\widetilde m_G(\alpha_k;\Gamma')
 \iff k\in\{p^j,p^{j+1}\}
\]
for every prime power $2\le k\le m-\ell_{\max}$. Since $p^j\le m-\ell_{\max}$, taking $k=p^j$ yields $\Gamma\not\equiv_G\Gamma'$. Hence $\mathcal D\cap\{p^j,p^{j+1}\}\ne\emptyset$ is necessary.

To establish the minimum size, set
\[
 \mathcal D_0=\{p^j:p\mid q,\ 1\le j\le h_p,\ j\equiv h_p\pmod 2\}.
\]
Because the pairs $\{p^j,p^{j+1}\}$ with $p^j\in\mathcal D_0$ are pairwise disjoint, any $\mathcal D$ satisfying the intersection condition satisfies
\[
 |\mathcal D|\ge|\mathcal D_0|=\sum_{p\mid q}\lceil h_p/2\rceil.
\]
Conversely, for each remaining required pair, we have $j<h_p$ and $p^{j+1}\in\mathcal D_0$, so $\mathcal D_0$ attains the bound.
\end{proof}

Note, however, that allowing indices with more than one prime divisor can reduce the number of assignings needed. For $G=W_7$ and $q=36$, \cref{thm:minimum-tests} requires at least two prime-power indices, since $h_2=h_3=1$. In contrast, the multiplicity of $\alpha_6$ alone determines $\Gamma$ up to isomorphism. Indeed, from \cref{main:wheels}\textup{(ii)} and \eqref{eq:torsion-product}, we obtain
\[
 \widetilde m_{W_7}(\alpha_6;\Gamma)
 =|\Gamma[6]|-|\Gamma[2]|-|\Gamma[3]|+1
 =(|\Gamma[2]|-1)(|\Gamma[3]|-1).
\]
According to \eqref{eq:p-power-count}, the four nonisomorphic abelian groups of order $36$ yield the four distinct multiplicities $2,6,8,24$.

Finally, we specialize to a single pair. Fix two nonisomorphic finite abelian groups $\Gamma,\Gamma'$ of the same order, and let $d_0$ be as in \eqref{eq:first-distinguishing-order}. \Cref{main:wheels}\textup{(i)} implies
\begin{equation}\label{eq:wheel-pair}
 W(\ell_1,\ldots,\ell_s)\text{ distinguishes }\Gamma,\Gamma'
 \iff m-\ell_{\max}\ge d_0.
\end{equation}
Whenever $m-\ell_{\max}\ge d_0$, the multiplicity of $\alpha_{d_0}$ alone distinguishes the pair in view of \cref{lem:first-difference}\textup{(i)} and \eqref{eq:adjacent-torsion}. For $W_m$, condition \eqref{eq:wheel-pair} reduces to $m\ge d_0+1$. Accordingly, $W_{d_0+1}$ is the smallest wheel distinguishing the pair.

\section{Minimality and order of distinguishing graphs}\label{sec:questions}

In \cref{sec:spoke-minimality,sec:minimum-order}, we retain the pair $\Gamma,\Gamma'$ in \eqref{eq:wheel-pair}, with $d_0$ as in \eqref{eq:first-distinguishing-order}.
A connected graph $G$ is \emph{minor-minimal} for $\Gamma,\Gamma'$ if it distinguishes them but none of its proper connected minors does.
Is $W_{d_0+1}$ minor-minimal, and when does it have minimum order among all connected graphs distinguishing the pair? From \eqref{eq:minor-forest}, every proper connected minor of $G$ is a minor of some $G/e$ or a spanning subgraph of some connected $G-e$. Applying \cref{thm:minor-monotonicity} therefore yields
\begin{equation}\label{eq:minor-minimality}
 G\text{ is minor-minimal}
 \iff
 \begin{cases}
  \Gamma\not\equiv_G\Gamma',\\
  \Gamma\equiv_{G/e}\Gamma' & (e\in E(G)),\\
  \Gamma\equiv_{G-e}\Gamma' & (e\in E(G),\ G-e\text{ connected}).
 \end{cases}
\end{equation}

\subsection{Minor-minimality after spoke deletion}\label{sec:spoke-minimality}

We use cyclic indices for the arc lengths, with $\ell_{s+1}=\ell_1$.

\begin{theorem}\label{thm:wheel-minimal}
The graph $G=W(\ell_1,\ldots,\ell_s)$ is minor-minimal for $\Gamma,\Gamma'$ if and only if
\[
 m-\ell_{\max}=d_0,\qquad
 |\{1\le i\le s:\ell_i=\ell_{\max}\}|\ge2,\qquad
 \ell_i+\ell_{i+1}>\ell_{\max}\quad(1\le i\le s).
\]
In particular, $W_{d_0+1}$ is minor-minimal.
\end{theorem}
\begin{proof}
If $m-\ell_{\max}<d_0$, then $G$ does not distinguish $\Gamma,\Gamma'$ by \eqref{eq:wheel-pair}, and the first condition also fails. We may therefore assume that $\ell_{\max}\le m-d_0$.
When $m=3$, we have $d_0=2$ and $G=K_4$, for which all three conditions hold and every proper connected minor is outerplanar, so $K_4$ is minor-minimal by \cref{thm:outerplanar-rigidity}.
Suppose now that $m\ge4$. Deleting a rim edge or contracting a spoke yields, up to parallel edges, a subgraph of the join of a vertex and a path, which is outerplanar.
Thus, by \cref{thm:outerplanar-rigidity} and \eqref{eq:minor-minimality}, only rim-edge contractions and spoke deletions remain to be checked.

Contracting a rim edge $e$ on arc $i$ shortens that arc by one. If $\ell_i=1$, the arc disappears, and by \eqref{eq:shores} we may replace the resulting parallel spokes with a single edge.
At least two spokes remain, since $s=2$ implies $\min\{\ell_1,\ell_2\}=m-\ell_{\max}\ge d_0\ge2$.
Thus $m-\ell_{\max}$ is unchanged if arc $i$ is the unique longest arc and decreases by one otherwise. Condition \eqref{eq:wheel-pair} therefore implies
\[
 \Gamma\equiv_{G/e}\Gamma'\quad\text{for every rim edge }e
 \iff m-\ell_{\max}=d_0\quad\text{and}\quad
 |\{1\le i\le s:\ell_i=\ell_{\max}\}|\ge2.
\]

Under these two conditions, let $f$ be the spoke at the terminal vertex of arc $i$ in the cyclic order.
For $s\ge3$, deleting $f$ merges arcs $i$ and $i+1$, so \eqref{eq:wheel-pair} shows that
\[
 \Gamma\equiv_{G-f}\Gamma'
 \iff\max\{\ell_{\max},\ell_i+\ell_{i+1}\}>m-d_0
 \iff\ell_i+\ell_{i+1}>\ell_{\max}.
\]
For $s=2$, $G-f$ is outerplanar and $\ell_1+\ell_2=m>\ell_{\max}$, so the same equivalence holds from \cref{thm:outerplanar-rigidity}.
This proves the characterization via \eqref{eq:minor-minimality}. Finally, all arc lengths of $W_{d_0+1}$ equal $1$, so all three conditions hold.
\end{proof}

\subsection{\texorpdfstring{Minimum order and the graphs $K_{2,t}$}{Minimum order and the graphs K(2,t)}}\label{sec:minimum-order}

Although $W_{d_0+1}$ is minor-minimal for $\Gamma,\Gamma'$, it need not have minimum order.
Let $n$ be the minimum number of vertices of a connected graph distinguishing the pair. Then $4\le n\le d_0+2$ by \cref{thm:outerplanar-rigidity,thm:wheel-minimal}.
Moreover, some simple graph of order $n$ distinguishes them by \eqref{eq:shores}.
Because this graph is a minor of $K_k$ for every $k\ge n$, \cref{thm:minor-monotonicity} and the minimality of $n$ yield
\begin{equation}\label{eq:complete-threshold}
 \Gamma\not\equiv_{K_k}\Gamma'\iff k\ge n.
\end{equation}
To relate $K_{2,t}$ to the threshold in \eqref{eq:complete-threshold}, we compare its shore matrix with that of $K_{t+1}$.
In any complete graph $K_{k+1}$, every nonempty set of vertices avoiding the root is a shore, so \eqref{eq:shore-matrix} gives
\begin{equation}\label{eq:complete-rows}
 \{x:x\text{ is a row of }M_{K_{k+1}}\}
 =\{0,1\}^k\setminus\{\mathbf 0\}.
\end{equation}

\begin{proposition}\label{prop:two-poles}
For every integer $t\ge2$,
\[
 \Gamma\not\equiv_{K_{2,t}}\Gamma'\iff \Gamma\not\equiv_{K_{t+1}}\Gamma'\iff t\ge n-1.
\]
The graph $K_{2,t}$ is minor-minimal for $\Gamma,\Gamma'$ if and only if $t=n-1$.
\end{proposition}
\begin{proof}
Let $\{u,v\}$ and $\{w_1,\ldots,w_t\}$ be the vertex classes of $K_{2,t}$, with $u$ as the root.
In both $K_{2,t}$ and $K_{2,t}+uv$, every bipartition separating $u$ and $v$ has connected parts.
By contrast, since $\{w_1,\ldots,w_t\}$ is independent and $t\ge2$, the shores containing neither $u$ nor $v$ are precisely the singletons $\{w_i\}$.
With columns ordered as $v,w_1,\ldots,w_t$, it follows from \eqref{eq:shores} and \eqref{eq:shore-matrix} that both graphs share the same shore matrix, with rows
\[
 (1,y)\quad(y\in\{0,1\}^t),
 \qquad
 (0,\mathbf e_i^\top)\quad(1\le i\le t),
\]
where $\mathbf e_i$ denotes the $i$th standard basis vector.

Fix a nonsingular square row submatrix $M_{K_{2,t}}[\mathcal S]$. Since its first column is nonzero, we may place a row $(1,x)$ first.
To clear the remaining entries of this row, we replace the column $\mathbf c_{w_i}$ by $\mathbf c_v-\mathbf c_{w_i}$ for each $i$ with $x_i=1$.
This unimodular operation changes $y_i$ to $1-y_i$ in every row of the first type and negates the unit row $(0,\mathbf e_i^\top)$ if present.
Adjusting row signs, we obtain
\[
 M_{K_{2,t}}[\mathcal S]\sim
 \begin{bmatrix}1&0\\{*}&D\end{bmatrix}
 \sim[1]\oplus D,
\]
where $D$ is a nonsingular $t\times t$ $(0,1)$-matrix. Its rows are therefore distinct and nonzero, which means $D$ is a row submatrix of $M_{K_{t+1}}$ from \eqref{eq:complete-rows}.
Conversely, given any nonsingular square row submatrix $D$ of $M_{K_{t+1}}$, setting $*=\mathbf1_t$ produces a row submatrix of $M_{K_{2,t}}$ consisting of distinct rows of the first type.
Because unimodular transformations and direct sums with identity matrices preserve kernel sizes, \cref{prop:square-comparison} yields the first equivalence and \eqref{eq:complete-threshold} the second.

For minor-minimality, it suffices to consider $t\ge n-1\ge3$ by the first assertion.
Deleting any edge of $K_{2,t}$ leaves $K_{2,t-1}$ with a pendant edge, and \cref{thm:outerplanar-rigidity,cor:block-equivalence} show that this graph distinguishes the pair if and only if $K_{2,t-1}$ does.
Similarly, contracting any edge yields $K_{2,t-1}+uv$, which has the same shore matrix as $K_{2,t-1}$ by the first paragraph.
Combining \eqref{eq:minor-minimality} with the first assertion we deduce
\[
 K_{2,t}\text{ is minor-minimal}\iff \Gamma\equiv_{K_{2,t-1}}\Gamma'\iff t<n\iff t=n-1.\qedhere
\]
\end{proof}

We now compare $n$ with the minimum order needed to realize the multiplicity in \cref{main:wheels}\textup{(ii)}.
For each prime power $d=p^j$ with $j\ge1$, let $n_d$ be the least number of vertices of a connected graph $G$ admitting an assigning $\alpha$ such that
\begin{equation}\label{eq:target-multiplicity}
 \widetilde m_G(\alpha;\Phi)
 =|\{\gamma\in\Phi:\operatorname{ord}(\gamma)=d\}|
 =|\Phi[d]|-|\Phi[d/p]|
\end{equation}
for every finite abelian group $\Phi$.
By \cref{lem:first-difference}\textup{(i)}, $d_0$ is a power of some prime $p$. Since $|\Gamma[d_0/p]|=|\Gamma'[d_0/p]|$ but $|\Gamma[d_0]|\ne|\Gamma'[d_0]|$ by \eqref{eq:first-distinguishing-order}, every graph realizing \eqref{eq:target-multiplicity} for $d=d_0$ distinguishes the pair.
As $W_{d_0+1}$ admits such an assigning by \cref{main:wheels}\textup{(ii)}, we have $n\le n_{d_0}\le d_0+2$.

To bound $n$ from below, fix $k\ge n$. By \eqref{eq:complete-threshold} and \cref{prop:square-comparison}, there is a nonsingular square row submatrix $D$ of $M_{K_k}$ with different kernel sizes over $\Gamma$ and $\Gamma'$. In view of \eqref{eq:kernel-smith} and \eqref{eq:first-distinguishing-order}, some invariant factor $d$ of $D$ satisfies $|\Gamma[d]|\ne|\Gamma'[d]|$ and hence $d\ge d_0$. Moreover, \eqref{eq:determinantal-divisor} yields $d\mid|\det D|$.
Recall that Hadamard's inequality gives $|\det A|\le\prod_{i=1}^k\|\mathbf r_i\|_2$ for any square matrix $A$ with rows $\mathbf r_1,\ldots,\mathbf r_k$. Because each row of the bordered matrix below has norm $\sqrt k$, we obtain
\begin{equation}\label{eq:order-bound}
 d_0\le|\det D|
 =\frac1{2^{k-1}}\biggl|\det\begin{bmatrix}
 1&\mathbf1_{k-1}^{\top}\\
 \mathbf1_{k-1}&J_{k-1}-2D
 \end{bmatrix}\biggr|
 \le\frac{k^{k/2}}{2^{k-1}},
\end{equation}
where the equality follows by subtracting the first row from each of the other rows.

Let $d=p^j$ be a prime power. To prove $n_d\le r+1$, it suffices to find $\mathcal S\subseteq\Bonds(K_{r+1})$ and $\mathbf a\in\Z^r$ such that
\[
 \{\mathbf x\in\Phi^r:M_{K_{r+1}}[\mathcal S]\mathbf x=0\}
 =\{\mathbf a\gamma:\gamma\in\Phi[d]\}
\]
for every finite abelian group $\Phi$, where $a_i=\pm1$ for some $i$ and $\mathbf a$ has a subset sum equal to $d/p$.
Because $\gamma=a_ix_i$ whenever $\mathbf x=\mathbf a\gamma$, the displayed equality, together with \eqref{eq:boundary-extension} and \eqref{eq:compatible-zero-set}, establishes the bijection in \cref{lem:exact-order}. For $\Phi=\Z_d$ and $\gamma=1$, the subset sum $d/p$ is a shore sum of order $p$ from \eqref{eq:complete-rows}.

Let $F_0=0$, $F_1=1$, and $F_{i+1}=F_i+F_{i-1}$ for $i\ge1$.
For related Fibonacci constructions of $(0,1)$-determinants, see \v{Z}ivkovi\'{c}~\cite[Section~4]{Zivkovic2006} and Shah~\cite[Section~3]{Shah2022}.
For each $r\ge1$, we construct a unit lower triangular $(0,1)$-matrix $Q$ of order $r$ and a vector $\mathbf a\in\Z^r$ such that
\begin{equation}\label{eq:fibonacci-sums}
 Q\mathbf a=\pm\mathbf e_1,\qquad
 \{\mathbf y^\top\mathbf a:\mathbf y\in\{0,1\}^r\}=\{-F_{r-1},\ldots,F_r\}.
\end{equation}
We proceed by induction on $r$, taking $Q=[1]$ and $\mathbf a=(1)$ for $r=1$.
Given such $Q$ and $\mathbf a$ for $r$, choose $\mathbf y\in\{0,1\}^r$ with $\mathbf y^\top\mathbf a=F_r$ and set
\[
 Q'=\begin{bmatrix}Q&0\\ \mathbf y^\top&1\end{bmatrix},\qquad
 \mathbf a'=\begin{bmatrix}-\mathbf a\\ F_r\end{bmatrix},\qquad
 Q'\mathbf a'=\begin{bmatrix}-Q\mathbf a\\ 0\end{bmatrix}=\pm\mathbf e_1.
\]
Then the subset sums of $\mathbf a'$ form the interval
\[
 \{-F_r,\ldots,F_{r-1}\}\cup\{0,\ldots,F_{r+1}\}
 =\{-F_r,\ldots,F_{r+1}\}.
\]

\begin{theorem}\label{thm:minimum-wheel}
For two nonisomorphic finite abelian groups $\Gamma,\Gamma'$ of the same order, let $d_0$ be as in \eqref{eq:first-distinguishing-order}. If $F_{k-1}<d_0\le F_k$, then
\[
 n\le n_{d_0}\le k+1,
\]
with equality throughout for $d_0\le8$. In particular, $W_{d_0+1}$ attains both minima if and only if $d_0\le4$.
\end{theorem}
\begin{proof}
Take $Q$ and $\mathbf a$ as in \eqref{eq:fibonacci-sums} with $r=k$. Write $d_0=p^j$ by \cref{lem:first-difference}\textup{(i)}.
Since $1\le d_0/p<d_0\le F_k$, both $d_0/p$ and $d_0$ are subset sums of $\mathbf a$. Choose $\mathbf y\in\{0,1\}^k$ with $\mathbf y^\top\mathbf a=d_0$.
By \eqref{eq:complete-rows}, the last $k-1$ rows of $Q$ and the row $\mathbf y^\top$ define shore equations on $K_{k+1}$.
For any finite abelian group $\Phi$ and $\mathbf x\in\Phi^k$, set $\gamma=a_1x_1$. Since $Q$ is unit lower triangular and $Q\mathbf a=a_1\mathbf e_1$ with $a_1=\pm1$,
\[
 (Q\mathbf x)_i=0\quad(2\le i\le k)
 \iff Q\mathbf x=\mathbf e_1x_1=Q(\mathbf a\gamma)
 \iff \mathbf x=\mathbf a\gamma.
\]
The remaining equation is $\mathbf y^\top\mathbf x=d_0\gamma=0$. Thus $n\le n_{d_0}\le k+1$.

For the equality statement, suppose $d_0\le8$ and $n\le k$. Then $3\le k\le6$, and \eqref{eq:order-bound} implies $F_{k-1}<d_0\le k^{k/2}/2^{k-1}$.
Since
\[
 (F_{k-1})_{k=3}^6=(1,2,3,5),\qquad
 \bigl(\lfloor k^{k/2}/2^{k-1}\rfloor\bigr)_{k=3}^6=(1,2,3,6),
\]
we must have $d_0=6$, contrary to \cref{lem:first-difference}\textup{(i)}. Thus $n=n_{d_0}=k+1$ for $d_0\le8$.
Finally, $k=d_0+1$ for $d_0\le4$, whereas $k\le d_0$ for $d_0\ge5$ since $F_{d_0}\ge d_0$. The last assertion then follows from \cref{main:wheels}\textup{(ii)}.
\end{proof}

The upper bound in \cref{thm:minimum-wheel} is already strict for $d_0=9$. On $K_7$, for example, consider the shore equations
\[
 x_i+y_i+x_{i+1}=x_i+y_i+y_{i+1}=0
 \qquad(1\le i\le3),
\]
where $x_4=x_1$ and $y_4=y_1$. Subtracting the two equations for each $i$ gives $x_{i+1}=y_{i+1}$, so $x_{i+1}=-2x_i$. Because $x_1=(-2)^3x_1$ is equivalent to $9x_1=0$, the solutions over any finite abelian group $\Phi$ are precisely
\[
 (x_1,x_2,x_3)=(y_1,y_2,y_3)=(\gamma,-2\gamma,4\gamma),
 \qquad \gamma\in\Phi[9].
\]
Since $x_1=\gamma$ and $x_1+x_2+x_3=3\gamma$, we have $n_9\le7$.
On the other hand, \eqref{eq:order-bound} with $k=6$ rules out $n\le6$, since $6^3/2^5<9$. Hence $n=n_9=7<8$.

Notice from \cref{lem:first-difference}\textup{(ii)} that every prime power occurs as $d_0$ in \eqref{eq:first-distinguishing-order}.
To determine the asymptotic growth of $n$ and $n_{d_0}$ as $d_0\to\infty$, we combine the Fibonacci construction in \eqref{eq:fibonacci-sums} with Shitov's method for representing integers as determinants of $(0,1)$-matrices \cite{Shitov2025}.

\begin{theorem}\label{thm:asymptotic-order}
For two nonisomorphic finite abelian groups $\Gamma,\Gamma'$ of the same order, let $d_0$ be as in \eqref{eq:first-distinguishing-order}. Then
\[
 n\sim n_{d_0}\sim\frac{2\log d_0}{\log\log d_0}
 \qquad(d_0\to\infty),
\]
uniformly over all such pairs.
\end{theorem}
\begin{proof}
Fix a sufficiently large prime power $d=p^j$ and put $r=\lfloor\log d/(\log\log d)^3\rfloor$.
For a unimodular $(0,1)$-matrix of order $r$, each entry of its inverse is, up to sign, a determinant of order $r-1$ and hence has absolute value at most $(r-1)^{(r-1)/2}$ by Hadamard's inequality.
Combining this bound with the construction of Alon and V\~u \cite[Section~2.4, including the final remark]{AlonVu1997}, we obtain a unimodular $(0,1)$-matrix $P$ of order $r$ such that, after permuting rows and columns,
\begin{equation}\label{eq:inverse-growth}
 (P^{-1})_{11}=-\sigma\lambda,\qquad
 \sigma\in\{-1,1\},\quad\lambda\in\Z_{\ge2},\qquad
 \log\lambda=\tfrac12 r\log r+O(r).
\end{equation}
Since $\log r\sim\log\log d$, we have $\log\lambda\sim\tfrac12 r\log r\sim\frac{\log d}{2(\log\log d)^2}$.
Next, choose $s$ minimal with $F_{s-1}\ge\lambda-1$. By \eqref{eq:fibonacci-sums}, we may take a unit lower triangular $(0,1)$-matrix $Q$ of order $s$ and a vector $\mathbf c\in\Z^s$ with $Q\mathbf c=-\mathbf e_1$, negating the vector if necessary.
Since $F_s\ge F_{s-1}\ge\lambda-1$, the subset sums of $\mathbf c$ include every integer from $1-\lambda$ to $\lambda-1$.
Now expand each $k\in\{d,d/p\}$ in base $\lambda$ as $k=\sum_{i=0}^t a_{k,i}\lambda^i$, where $t=\lfloor\log_\lambda d\rfloor$ and $a_{k,i}\in\{0,\ldots,\lambda-1\}$.
As $|\sigma^ia_{k,i}|<\lambda$, we can choose the columns of $E_k\in\{0,1\}^{s\times(t+1)}$ so that
\[
 \mathbf c^\top E_k=(a_{k,0},\sigma a_{k,1},\ldots,\sigma^ta_{k,t}).
\]

Now set $G=K_{rt+2s+2}$ and group its nonroot coordinates as $x_0,\mathbf z_0,\ldots,\mathbf z_{t-1},\allowbreak\mathbf y^{(d)},\mathbf y^{(d/p)}$, where each $\mathbf z_i$ has $r$ coordinates and each $\mathbf y^{(k)}$ has $s$.
Write $x_{i+1}=(\mathbf z_i)_1$ for $0\le i<t$ and $\mathbf x=(x_0,\ldots,x_t)^\top$.
From \eqref{eq:complete-rows}, the following are shore equations:
\[
 P\mathbf z_i+\mathbf e_1x_i=0\;(0\le i<t),\qquad Q^\top\mathbf y^{(k)}+E_k\mathbf x=0\;(k\in\{d,d/p\}).
\]
Deleting the column of $x_0$ leaves a block lower triangular matrix with unimodular diagonal blocks $P,\ldots,P,Q^\top,Q^\top$.
Thus, over any finite abelian group $\Phi$, each $x_0=\gamma\in\Phi$ determines all remaining coordinates uniquely as fixed integer multiples of $\gamma$.
Using \eqref{eq:inverse-growth} and $Q\mathbf c=-\mathbf e_1$, the two systems yield
\[
 \begin{aligned}
 x_{i+1}&=-(P^{-1})_{11}x_i=(\sigma\lambda)^{i+1}\gamma
 &&(0\le i<t),\\
 y_1^{(k)}&=-(Q\mathbf c)^\top\mathbf y^{(k)}
 =\mathbf c^\top E_k\mathbf x
 =\sum_{i=0}^t\sigma^ia_{k,i}(\sigma\lambda)^i\gamma=k\gamma
 &&(k\in\{d,d/p\}).
 \end{aligned}
\]
Adding the shore equation $y_1^{(d)}=0$ restricts $\gamma$ to $\Phi[d]$. Because $x_0=\gamma$ and $y_1^{(d/p)}=(d/p)\gamma$, \cref{lem:exact-order} establishes \eqref{eq:target-multiplicity} on $G$.

Finally, the minimality of $s$ and the bound $F_{i+2}\ge2F_i$ imply $s=O(\log\lambda)$, whence
\[
 n_d\le rt+2s+2\le\frac{r\log d}{\log\lambda}+O(\log\lambda)=(2+o(1))\frac{\log d}{\log\log d}.
\]
For sufficiently large $d_0$, \cref{thm:minimum-wheel} and this bound imply $n\le n_{d_0}<\log d_0$, so \eqref{eq:order-bound} with $k=n$ yields
\[
 2\log d_0\le n\log n\le n\log\log d_0.
\]
The asserted asymptotics then follow uniformly over all such pairs.
\end{proof}

\subsection[Cyclic versus noncyclic abelian groups of prime-power order]{Cyclic versus noncyclic abelian groups of order $p^a$}

For a prime $p$ and an integer $a\ge2$, set
\begin{equation}\label{eq:prime-graph-class}
 \mathcal G_{p,a}\coloneqq
 \{G:G\text{ is connected and }\Z_{p^a}\not\equiv_G\Z_p^a\}.
\end{equation}
According to \cref{cor:cyclic-elementary}, a connected graph belongs to $\mathcal G_{p,a}$ if and only if it distinguishes some pair of abelian groups of order $p^a$, or equivalently, distinguishes $\Z_{p^a}$ from every noncyclic abelian group of order $p^a$. To determine the minimum order of a graph in $\mathcal G_{p,a}$, let $t_{p,a}$ be the least order of a square $(0,1)$-matrix $D$ with $\det D\in p\Z\setminus p^a\Z$.
Since $|\det(J_{p+1}-I_{p+1})|=p$ from \eqref{eq:all-ones-determinant} and all $(0,1)$-determinants of order at most two belong to $\{0,\pm1\}$, we have $3\le t_{p,a}\le p+1$.

\begin{theorem}\label{thm:min-order}
Let $p$ be a prime and $a\ge2$ an integer.
\begin{enumerate}[label=\textup{(\roman*)}]
\item A connected graph $G$ belongs to $\mathcal G_{p,a}$ if and only if $\det D\in p\Z\setminus p^a\Z$ for some square submatrix $D$ of $M_G$.
\item The minimum order of a graph in $\mathcal G_{p,a}$ is $t_{p,a}+1$, attained by the complete graph $K_{t_{p,a}+1}$.
\end{enumerate}
\end{theorem}
\begin{proof}
\textup{(i)} In view of \cref{cor:cyclic-elementary}\textup{(i)}, $G\in\mathcal G_{p,a}$ if and only if $d_{\mathcal S,j}\in p\Z\setminus p^a\Z$ for some $\mathcal S\subseteq\Bonds(G)$ and $1\le j\le r_{\mathcal S}$. Fix such an $\mathcal S$ and choose the least such $j$. From \eqref{eq:factor-divisibility} and the minimality of $j$, we have $p\nmid d_{\mathcal S,i}$ for $i<j$. Identity \eqref{eq:determinantal-divisor} therefore yields
\[
 \gcd_D|\det D|=\prod_{i=1}^j d_{\mathcal S,i}\in p\Z\setminus p^a\Z,
\]
where $D$ ranges over all $j\times j$ submatrices of $M_G[\mathcal S]$. Thus $p$ divides every such determinant and $p^a$ fails to divide at least one.
Conversely, suppose that $\det D\in p\Z\setminus p^a\Z$ for some square submatrix $D$ of $M_G$.
Applying \cref{lem:shore-completion}, $D$ extends to a square row submatrix $M_G[\mathcal S]$ for which \eqref{eq:determinantal-divisor} implies
\[
 \prod_{i=1}^{r_{\mathcal S}}d_{\mathcal S,i}
 =|\det M_G[\mathcal S]|=|\det D|\in p\Z\setminus p^a\Z.
\]
Hence $p$ divides at least one invariant factor and $p^a$ divides none.

\textup{(ii)} Since $M_G$ has $|V(G)|-1$ columns, \textup{(i)} gives $t_{p,a}\le |V(G)|-1$ for every $G\in\mathcal G_{p,a}$.
A matrix attaining $t_{p,a}$ is nonsingular, and its rows are therefore distinct and nonzero.
From \eqref{eq:complete-rows}, these rows occur in $M_{K_{t_{p,a}+1}}$. Consequently, $K_{t_{p,a}+1}\in\mathcal G_{p,a}$ by \textup{(i)}.
\end{proof}

As an immediate application, let $\Gamma$ be an abelian group of order $p^a$ and exponent $p^h$, where $h\ge2$.
Because condition~\textup{(iii)} of \cref{thm:support-rigidity} depends on $\Gamma$ only through its exponent, applying the theorem to $\Gamma$ and $\Z_{p^h}$ and using \eqref{eq:prime-graph-class}, we obtain
\begin{equation}\label{eq:exponent-class}
 \Supp(G,\Gamma)\not\subseteq\Supp(G,\Z_p^a)
 \iff\Gamma\not\equiv_G\Z_p^a
 \iff G\in\mathcal G_{p,h}.
\end{equation}
\Cref{thm:min-order}\textup{(ii)} therefore identifies $t_{p,h}+1$ as the minimum order of a connected graph distinguishing $\Gamma$ from $\Z_p^a$.

Combining \eqref{eq:prime-graph-class} with \cref{thm:minor-monotonicity}, we see that a connected graph belongs to $\mathcal G_{p,a}$ if and only if it contains a minor-minimal member of this class as a minor.
For the pair $(\Z_{p^a},\Z_p^a)$, both $d$-torsion subgroups are trivial for $1\le d<p$ in view of \eqref{eq:p-torsion}, whereas \eqref{eq:p-power-count} yields $|\Z_{p^a}[p]|=p<p^a=|\Z_p^a[p]|$.
Thus $d_0=p$ from \eqref{eq:first-distinguishing-order}, and $n=t_{p,a}+1$ from \cref{thm:min-order}\textup{(ii)}. Accordingly, \eqref{eq:wheel-pair} and \cref{prop:two-poles} imply
\[
W(\ell_1,\ldots,\ell_s)\in\mathcal G_{p,a}\iff m-\ell_{\max}\ge p,\qquad K_{2,t}\in\mathcal G_{p,a}\iff t\ge t_{p,a}\qquad(t\ge2).
\]
\Cref{thm:wheel-minimal} with $d_0=p$ characterizes the minor-minimal members of $\mathcal G_{p,a}$ of the first form, including $W_{p+1}$ and $W(p,p)$.
\Cref{prop:two-poles} identifies $K_{2,t_{p,a}}$ as the only minor-minimal member of the second form. When $p\in\{2,3\}$, \cref{cor:two-three} with $\Gamma=\Z_{p^a}$ shows that the minor-minimal members of $\mathcal G_{2,a}$ and $\mathcal G_{3,a}$ are precisely the graphs in $\{K_4,K_{2,3}\}$ and $\mathcal F$, respectively.
Indeed, the graphs in each list are pairwise nonisomorphic and have the same number of edges, so none is a minor of another, and \eqref{eq:wheel-obstructions} shows that every graph in these lists belongs to one of the two families above.

Suppose $p\ge5$. The complete graph $K_{t_{p,a}+1}$ has minimum order in $\mathcal G_{p,a}$ in view of \cref{thm:min-order}\textup{(ii)}.
Choose a minor $H$ of $K_{t_{p,a}+1}$ that is minor-minimal in $\mathcal G_{p,a}$.
As $H$ also has minimum order in $\mathcal G_{p,a}$, \cref{thm:minimum-wheel} with $d_0=p\le F_p$ implies
\[
 |V(H)|=t_{p,a}+1\le n_p\le p+1.
\]
The members of $\mathcal G_{p,a}$ in the two families have orders $m+1\ge p+2>|V(H)|$ and $t+2\ge t_{p,a}+2>|V(H)|$, respectively. Hence $H$ belongs to neither family, which naturally raises the following problem.

\begin{question}\label{ques:minimal}
For each prime $p\ge5$ and integer $a\ge2$, what are the minor-minimal members of $\mathcal G_{p,a}$?
\end{question}

For each prime $p$, \cref{thm:min-order}\textup{(i)} yields $\mathcal G_{p,2}\subseteq\mathcal G_{p,3}\subseteq\cdots$.
Set $\mathcal G_p\coloneqq\bigcup_{a\ge2}\mathcal G_{p,a}$.
Because $\bigcup_{a\ge2}(p\Z\setminus p^a\Z)=p\Z\setminus\{0\}$, a connected graph $G$ belongs to $\mathcal G_p$ if and only if $0\ne\det D\in p\Z$ for some square submatrix $D$ of $M_G$. Applying \cref{thm:asymptotic-order} to $(\Z_{p^a},\Z_p^a)$, we obtain $t_{p,a}+1\sim n_p\sim 2\log p/\log\log p$ as $p\to\infty$, uniformly for $a\ge2$, so $\tfrac12 n_p\log n_p\sim\log p$.
Fix a sufficiently large prime $p$ and a connected graph $G$ with $|V(G)|\le n_p$.
Every $k\times k$ submatrix $D$ of $M_G$ satisfies $k\le |V(G)|-1$. Hadamard's inequality and the preceding asymptotic estimate imply
\[
 |\det D|\le k^{k/2}\le n_p^{n_p/2}<p^2.
\]
Hence, for every $a\ge2$, $p^a\mid\det D$ if and only if $\det D=0$. It follows from \cref{thm:min-order}\textup{(i)} that
\begin{equation}\label{eq:small-order-stability}
 G\in\mathcal G_p\iff G\in\mathcal G_{p,a}\iff G\in\mathcal G_{p,2}
 \qquad(a\ge2,\ |V(G)|\le n_p).
\end{equation}
As $t_{p,2}+1\le n_p$, \cref{thm:min-order}\textup{(ii)} and \eqref{eq:small-order-stability} show that all these classes have the same members of minimum order, so $t_{p,a}=t_{p,2}$ for every $a\ge2$.
Every connected minor of $G$ has at most $n_p$ vertices, so \eqref{eq:small-order-stability} applies to it as well. Therefore, the classes also have the same minor-minimal members of order at most $n_p$.
In particular, the graph $H$ chosen above for $a=2$ lies outside both families and is minor-minimal in every $\mathcal G_{p,a}$ with $a\ge2$.

We now fix an arbitrary prime $p$ and consider graphs of unrestricted order.

\begin{proposition}\label{prop:stabilization}
For each prime $p$, there is an integer $a_p\ge2$ such that, for every integer $a\ge2$, the equality $\mathcal G_{p,a}=\mathcal G_p$ holds if and only if $a\ge a_p$.
\end{proposition}
\begin{proof}
According to the Graph Minor Theorem~\cite[10.5]{RobertsonSeymour2004}, $|\mathcal H_p|<\infty$, where $\mathcal H_p$ denotes the set of minor-minimal members of $\mathcal G_p$ up to isomorphism.
As the classes $\mathcal G_{p,a}$ increase to $\mathcal G_p$, we may set $a_p=\min\{a\ge2:\mathcal H_p\subseteq\mathcal G_{p,a}\}$.
Every member of $\mathcal G_p$ has a minor in $\mathcal H_p$.
Therefore, \eqref{eq:prime-graph-class} and \cref{thm:minor-monotonicity} imply
\[
 \mathcal G_{p,a}=\mathcal G_p
 \iff\mathcal H_p\subseteq\mathcal G_{p,a}
 \iff a\ge a_p.\qedhere
\]
\end{proof}

For each prime $p\ge5$, \cref{prop:stabilization} reduces \cref{ques:minimal} to the cases $2\le a\le a_p$, while its proof shows that $a_p=2\iff\mathcal H_p\subseteq\mathcal G_{p,2}$.
In view of \cref{thm:min-order}\textup{(i)}, this inclusion holds if and only if $M_H$ has a square submatrix $D$ with $\det D\in p\Z\setminus p^2\Z$ for every $H\in\mathcal H_p$. Whereas \cref{cor:two-three} establishes $a_2=a_3=2$, for every sufficiently large prime $p$ we have $t_{p,a}=t_{p,2}$ for all $a\ge2$, so combining \eqref{eq:wheel-pair} with \cref{prop:two-poles} yields $G\in\mathcal G_p\iff G\in\mathcal G_{p,2}$ for every $G$ of the form $W(\ell_1,\ldots,\ell_s)$ or $K_{2,t}$.
Consequently, every $H\in\mathcal H_p\setminus\mathcal G_{p,2}$ lies outside both families and, from \eqref{eq:small-order-stability}, satisfies $|V(H)|>n_p$. Whether any such obstruction exists remains open, leading to our final question.

\begin{question}\label{ques:exponent}
Is $a_p=2$ for every prime $p\ge5$?
\end{question}
\section*{Acknowledgments}
This work was supported by the Guangdong Basic and Applied Basic Research Foundation (Grant No.~2026A1515012237).

\section*{Declaration of generative AI and AI-assisted technologies}
During the preparation of this paper, the author used OpenAI Codex to explore proof strategies, simplify and check mathematical arguments, and assist with the literature search and revision of the manuscript. The author has verified all mathematical arguments and takes full responsibility for the content of this paper.

\end{document}